\documentclass[12pt,twoside]{article}
\usepackage{amsmath,amssymb,amsfonts,amsthm}
\usepackage{graphicx}
\usepackage{booktabs}
\usepackage{enumerate}
\usepackage{tikz}
\usepackage{cite}
\usepackage[hidelinks]{hyperref}

\usepackage[letterpaper,textwidth=17.2cm,textheight=22.6cm,centering,headsep=0.8cm]{geometry}
\numberwithin{equation}{section}

\theoremstyle{plain}
\newtheorem{theorem}{Theorem}[section]
\newtheorem{lemma}[theorem]{Lemma}
\newtheorem{proposition}[theorem]{Proposition}
\newtheorem{corollary}[theorem]{Corollary}

\theoremstyle{definition}
\newtheorem{definition}[theorem]{Definition}
\newtheorem{example}[theorem]{Example}
\newtheorem{problem}[theorem]{Problem}

\theoremstyle{remark}
\newtheorem{remark}[theorem]{Remark}

\newcommand{\R}{\mathbb{R}}
\newcommand{\Z}{\mathbb{Z}}

\newcommand{\F}{\mathbb{F}}

\newcommand{\C}{\mathcal{C}}
\newcommand{\cO}{\mathcal{O}}
\newcommand{\Aut}{\operatorname{Aut}}
\newcommand{\Hom}{\operatorname{Hom}}
\newcommand{\conv}{\operatorname{conv}}
\newcommand{\supp}{\operatorname{supp}}

\newcommand{\vol}{\operatorname{vol}}
\newcommand{\rank}{\operatorname{rank}}
\newcommand{\Apl}{A_{(p,\lambda)}}
\newcommand{\Pl}{P_\lambda}
\newcommand{\Dl}{D(\lambda)}

\renewcommand{\Pr}{\operatorname{Pr}}

\begin{document}
\pagestyle{myheadings}
\markboth{Arsheya, Rameez}{Convex Geometry of Automorphism Orbit Codes}

\title{Convex Geometry of Automorphism Orbit Codes}
\author{Arsheya Bazaz$^a$, Rameez Raja$^a$\\
$^{a}${\em Department of Mathematics, National Institute of Technology Srinagar,}\\
{Hazratbal, Srinagar-190006, Jammu and Kashmir, India}\\
arsheyabazaz@gmail.com; rameeznaqash@nitsri.ac.in}
\date{}
\maketitle
\thispagestyle{empty}

\noindent{\footnotesize \textbf{Abstract.} For a partition $\lambda$ and a prime $p$, the automorphism orbit codes
of Mesnager and Raja \cite {b18} are binary non-linear codes attached to the $\Aut(\Apl)$-orbits of
$\Apl=\Z/p^{\lambda_1}\Z\oplus\cdots\oplus\Z/p^{\lambda_r}\Z$. We show that, with coordinates indexed by the orbit
cover relation, their codewords are exactly the characteristic vectors of the order ideals of a planar poset $\Pl$, so
the code polytope is Stanley's order polytope of $\Pl$. This gives us formulae for the number of codewords,
dimension, facets and width, a characterisation of edges, graph diameter
at most two, volumes and Ehrhart polynomials in terms of flags of orbits, and an exact criterion for unimodular
equivalence with the chain polytope of canonical representatives. For general binary codes we prove that support
covers are edges of the code polytope, reprove Kashyap's dimension formula \cite{b15}, and determine which automorphisms of
$\Z/p^k\Z$ act linearly on $p$-adic digits. As applications, maximum-likelihood decoding of orbit codes over any
memoryless binary-input channel is a unimodular linear program which can be solved by one minimum cut; we also give
closed-form decoders for the Z-channel and the erasure channel, relate orbit codes to PSK set partitioning, and show
that their rate is $O(\log n/\sqrt n)$.\\


}

\section{Introduction}

Let $\C\subseteq\F_2^n$ be a binary code and let a codeword $\mathbf{x}\in\C$ be sent over a memoryless binary-input
channel. Given the received word $\mathbf{y}=(y_1,\dots,y_n)$, the maximum-likelihood (ML) decoding problem asks for a
codeword maximising $\Pr[\mathbf{y}\mid\mathbf{x}]$. Feldman, Wainwright and Karger~\cite{b10} observed that, after
identifying each codeword $\mathbf{x}=(x_1,\dots,x_n)$, $x_i\in\F_2=\{0,1\}$, with the point $(x_1,\dots,x_n)\in\R^n$,
ML decoding is equivalent to the minimisation of the linear function
$\label{eq:ml}
\mathbf{x}\longmapsto\langle\gamma,\mathbf{x}\rangle,\gamma_i=\log\frac{\Pr(y_i\mid x_i=0)}{\Pr(y_i\mid x_i=1)},$ over the vertices of the \emph{code polytope} $\conv(\C)\subseteq[0,1]^n$. Linear programming over $\conv(\C)$ would
therefore solve ML decoding exactly, but for linear codes of interest the polytope $\conv(\C)$ has a large number of
facets and Feldman et al.\ \cite{b10} replace it with a relaxation (the fundamental polytope) which admits fractional
\emph{pseudocodewords}. The facial structure of code polytopes is thus directly relevant to decoding; the relevant
background on $0/1$-polytopes can be found in Ziegler~\cite{b32,b33}.

The convex geometry of code polytopes of binary linear codes was studied systematically by Kashyap~\cite{b15}. He
surveyed the known results on the dimension and the minimal polyhedral representation of the code polytope
$P(\C)=\conv(\C)$, showed that two codewords are adjacent on $P(\C)$ if and only if their sum is a minimal codeword,
described the complete face structure of the polytope of the even weight code, proved that every $3$-dimensional face
of a code polytope is affinely equivalent to a cube, a triangular prism, a square pyramid or a tetrahedron, and
characterised simple code polytopes and simplicial ones; in
particular $P(\C)$ is a simplex if and only if $\C$ is a simplex code. The present paper may be read as a non-linear
counterpart of~\cite{b15}: the automorphism orbit codes we study are not linear, but their code polytopes turn out to have
a complete and very explicit description, and several results of~\cite{b15} have exact analogues for them (compare
Theorem~\ref{thm:dim} with \cite[Theorem 2.1]{b15}, Theorem~\ref{thm:hibiliedges} with \cite[Theorem 4.1]{b15}, and
Theorem~\ref{thm:main8}(d) with \cite[Lemmas 5.3 and 5.4]{b15}).

A second line of work concerns codes built from groups. Loeliger~\cite{b16,b17} and Forney~\cite{b12} showed that when two
or more signals are transmitted, a group structure is often better suited than a finite-field structure, and orbit
codes appear naturally both in network coding~\cite{b30} and in the study of homomorphism codes~\cite{b8}; binary
codes generated by graphs and partitions have been studied in~\cite{b20,b23}. In~\cite{b18} Mesnager and Raja associated
to each partition $\lambda=(\lambda_1,\dots,\lambda_r)$ of a positive integer $n$ and each prime $p$ the finite abelian
$p$-group
\begin{equation}\label{eq:Apl}
\Apl=\Z/p^{\lambda_1}\Z\oplus\Z/p^{\lambda_2}\Z\oplus\cdots\oplus\Z/p^{\lambda_r}\Z,
\end{equation}
and constructed from the action $\Aut(\Apl)\times\Apl\to\Apl$ a variable length binary non-linear code, the
\emph{automorphism orbit code} of $\Apl$. Its bit strings are indexed by the $\Aut(\Z/p^\eta\Z)$-orbits
$\cO_{p^t,\eta}=\{p^ta:\gcd(a,p)=1\}$ of the cyclic constituents, and they are partially ordered by the \emph{orbit
cover} relation \cite[Proposition 2.1]{b18}: the bit string of $\cO_{p^t,\eta}$ covers that of $\cO_{p^l,\mu}$ if and
only if $t\le l$ and $\eta-t\ge\mu-l$. A lattice of such codes isomorphic to Young's lattice was constructed
in~\cite[Corollary 2.3]{b18}. In~\cite{b19} the order ideals of this poset generated by the bit strings of orbit
representatives were studied in detail: they correspond to the $\Aut(\Apl)$-orbits \cite[Theorem 3.1 and
Corollary 3.3]{b19}, their number is given by an explicit product formula \cite[Theorem 3.2]{b19}, and the associated
characteristic subgroups (the signature codes) and the orbits have sizes which are, respectively, a power of $p$ and a
polynomial in $p$ \cite[Theorems 4.1 and 4.2]{b19}.

The purpose of this paper is to bring these two lines together. Our starting observation is that the orbit cover poset
of the distinct nonzero cyclic orbits is precisely the poset $\Pl$ which Dutta and Prasad~\cite{b9} used to
parametrise the orbits of the full automorphism group on $\Apl$. Attaching to each $\Aut(\Apl)$-orbit the
characteristic vector of its order ideal, as provided by the correspondence of~\cite{b9,b19}, we obtain a binary code
whose codewords are precisely the characteristic vectors of the order ideals of $\Pl$. Consequently the code polytope
of an automorphism orbit code is the \emph{order polytope} $\cO(\Pl)$ of Stanley~\cite{b28}. This identification turns
questions about orbit codes into questions about a very concrete family of posets in the plane, and conversely it gives
the abstract theory of order polytopes a natural coding-theoretic and group-theoretic interpretation.

In this paper we develop the convex geometry of automorphism orbit codes and use it to obtain both structural and
algorithmic results. We begin, in Section~\ref{sec:codepoly}, with general facts about code polytopes: the dimension of
the code polytope of any binary linear code equals the number of distinct nonzero columns of a generator matrix
(Theorem~\ref{thm:dim}, a reformulation of the dimension theorem recorded by Kashyap~\cite{b15}, with a new proof), every
cover in the support order of an arbitrary binary code is an edge of its code polytope while the converse fails
(Theorem~\ref{thm:cover}), and an orbit of a vector under a linear group is never itself a linear code
(Proposition~\ref{prop:orbitnotlinear}). In Section~\ref{sec:linrep} we show that multiplication by a unit $u$ of
$\Z/p^k\Z$ acts $\F_p$-linearly on $p$-adic digit vectors only when $k=1$ or $u\equiv1\pmod{p^{k-1}}$
(Theorem~\ref{thm:linear}), so that the equivariant linear framework is the permutation module, in which invariant
codewords are constant on orbits (Proposition~\ref{prop:invariant}). Section~\ref{sec:orbits} gives a complete and
elementary proof that the $\Aut(\Apl)$-orbits are in bijection with the order ideals of $\Pl$, that degeneration of
orbits corresponds to inclusion of ideals, and that every orbit has a canonical representative supported on an
antichain (Theorem~\ref{thm:orbits}); this leads to the orbit code $\C_\lambda$. In Section~\ref{sec:planar} we
realise $\Pl$ as a set of lattice points on the diagonals $h-s\in\Dl$ of a quadrant of $\Z^2$ with the product order,
and we give a new proof of the product formula of~\cite{b19} for the number of orbits, together with an alternative
expression as a sum over antichains (Theorem~\ref{thm:count} and Corollary~\ref{cor:antichainsum}), and closed formulas
for the width (Theorem~\ref{thm:width}) and the number of cover relations (Theorem~\ref{thm:covers}). Sections 7 and 8
identify the code polytope
of $\C_\lambda$ with the order polytope $\cO(\Pl)$ and describe it completely: it has dimension $\sum_{d\in\Dl}d$, its
facets are counted in Theorem~\ref{thm:main8}, two orbits are adjacent if and only if their ideals are nested with
connected difference, its graph has diameter at most two, it is a simplex exactly when all parts of $\lambda$ lie in
$\{\lambda_1,\lambda_1-1\}$, and its volume and Ehrhart polynomial count flags of orbits under degeneration. In
Section~\ref{sec:chain} we show that the supports of canonical representatives span Stanley's chain polytope
$\mathcal{Q}(\Pl)$, give a self-contained proof of the Hibi--Li criterion with a facet difference formula and an
explicit triangular unimodular map (Theorem~\ref{thm:hibili}), and deduce that $\cO(\Pl)$ and $\mathcal{Q}(\Pl)$ are
unimodularly equivalent if and only if $\Dl\subseteq\{1,2,\lambda_1-1,\lambda_1\}$ and $\{2,3,4\}\not\subseteq\Dl$
(Theorem~\ref{thm:unimod}). Section~\ref{sec:appl} is devoted to applications: maximum-likelihood decoding of orbit
codes over any memoryless binary-input channel is an exact linear program with a totally unimodular constraint matrix
(Theorem~\ref{thm:mlLP}) and reduces to a single minimum $s$--$t$ cut (Theorem~\ref{thm:mincut}). We then consider
specific channels and modulation: over the Z-channel the maximum-likelihood decoder simply takes the down-closure of
the received support and succeeds with probability $(1-q)^{|\max(I)|}$ (Theorem~\ref{thm:zchannel}), over the erasure
channel unique decoding succeeds exactly when no position on the boundary of the transmitted ideal is erased
(Theorem~\ref{thm:erasure}), cyclic orbit codes are the thermometer codes of flash analogue-to-digital conversion, and
for $2^k$-ary phase shift keying the orbit codeword of a label difference determines the worst-case Euclidean distance
(Proposition~\ref{prop:psk}). We also show that the rate of an automorphism orbit code tends to zero, at most like
$O(\log n/\sqrt n)$, with explicit upper and lower bounds (Theorem~\ref{thm:rate}); this redundancy is precisely what
provides the structure behind the exact and efficient decoding described above. Section~\ref{sec:appl} closes with
subcodes of larger minimum distance and the counting of flags of orbits. Finally, Section~\ref{sec:young} relates the
polytopes attached to different partitions through coordinate projections, and Section~\ref{sec:open} collects open
problems.

\section{Preliminaries}\label{sec:prelim}

In this section we fix notation and collect the background used throughout the paper. We recall the basic notions of
binary codes and code polytopes, prove a result on faces of polytopes (in particular of $0/1$-polytopes) which is used
repeatedly in later sections, review posets, order ideals and distributive lattices, and finally recall finite abelian
$p$-groups, their automorphism orbits and the orbit cover relation of Mesnager and Raja on which the automorphism orbit
codes are built.

\subsection{Binary codes and code polytopes}

A binary code of length $n$ is a subset $\C\subseteq\F_2^n$;
it is called as \emph{linear} if it is an $\F_2$-subspace. For an $[n,k,d]$ code, the \emph{dimension}, denoted by $\dim\C=k$ and its \emph{minimum distance} is $d$. The \emph{support} of $\mathbf{c}=(c_1,\dots,c_n)$ is given as $\supp(\mathbf{c})=\{i:c_i=1\}$, its \emph{Hamming weight} is $\operatorname{wt}(\mathbf{c})=|\supp(\mathbf{c})|$ and the \emph{Hamming distance} is $d(\mathbf{c},\mathbf{c}')=\operatorname{wt}(\mathbf{c}+\mathbf{c}')=|\supp\mathbf{c}\,\triangle\,\supp\mathbf{c}'|$.
For a linear code the minimum distance equals the minimum weight of a nonzero codeword. The Hamming code $\mathcal{H}_r$ is the $[2^r-1,2^r-1-r,3]$ code in which the columns of the parity check matrix are non zero vectors of $\F_2^r$. We identify $\F_2^n$ with the vertex set $\{0,1\}^n$ of the unit cube $[0,1]^n\subseteq\R^n$; this identification is a
map of sets. The \emph{code polytope} of $\C$ is $\conv(\C)\subseteq[0,1]^n$~\cite{b10}. It is a $0/1$-polytope~\cite{b33}. The choice of a generator matrix plays no role in the definition: $\conv(\C)$ depends only on the set of codewords and on the ordering of the coordinates.

\subsection{Polytopes}

We use standard terminology~\cite{b32}. A \emph{polytope} is the convex hull of finitely many points of $\R^n$; its
dimension is the dimension of its affine hull. A point $x$ of a convex set is called as an \emph{extreme} point if it is not of the form
$\theta y+(1-\theta)z$ with $y\ne z$ in the set and $0<\theta<1$; a vertex (a face $\{x\}$) is extreme, since such a valid
inequality attains equality at $y$ and $z$. A linear inequality
$\langle a,x\rangle\le b$ is said to be \emph{valid} for a polytope $Q$ if it holds for all $x\in Q$; the set
$F=Q\cap\{\langle a,x\rangle=b\}$ is then called as a \emph{face}. Faces of dimension $0$, $1$ and $\dim Q-1$ are called vertices,
edges and facets respectively. The \emph{graph} of $Q$ has the vertices of $Q$ as nodes and its edges as links. We shall use the
following standard facts repeatedly; parts (a)--(d) can be found in \cite[Chapter 2]{b32} and~\cite{b33}, and we
include brief proofs for the convenience of the reader.

\begin{lemma}\label{lem:faces}
Let $V\subseteq\R^n$ be finite and $Q=\conv(V)$.
\begin{enumerate}[(a)]
\item If $F$ is a face of $Q$, then $F=\conv(F\cap V)$. In particular every vertex of $Q$ belongs to $V$.
\item A face of a face of $Q$ is a face of $Q$, and the intersection of two faces of $Q$ is a face of $Q$.
\item If $Q\subseteq[0,1]^n$ and $K$ is a face of the cube $[0,1]^n$, then $Q\cap K$ is a face of $Q$.
\item If $V\subseteq\{0,1\}^n$, then every point of $V$ is a vertex of $Q$.
\item Let $V\subseteq\{0,1\}^n$ and let $u\ne w$ be points of $V$. If $\frac12(u+w)=\frac12(u'+w')$ for some
$u',w'\in V$ with $\{u',w'\}\ne\{u,w\}$, then $[u,w]$ is not an edge of $Q$.
\end{enumerate}
\end{lemma}

\begin{proof}
(a) If $F=Q\cap\{\langle a,x\rangle=b\}$ with $\langle a,x\rangle\le b$ valid on $Q$, and $x=\sum_v\lambda_vv\in F$ is
a convex combination of points of $V$, then $b=\sum_v\lambda_v\langle a,v\rangle\le b$ forces $\langle a,v\rangle=b$
whenever $\lambda_v>0$; thus, $F=\conv(F\cap V)$.

(b) If $G$ is the face of $F$ defined by $\langle c,x\rangle\le e$,
then for $M>0$ large enough the inequality $\langle c+Ma,x\rangle\le e+Mb$ is valid on $Q$ and defines $G$; and
$F_1\cap F_2$ is defined by the sum of the defining inequalities. See \cite[Chapter 2]{b32}.

(c) A face $K$ of the cube
is given by $x_i=1$ $(i\in S_1)$ and $x_i=0$ $(i\in S_0)$, and the valid inequality
$\sum_{i\in S_0}x_i-\sum_{i\in S_1}x_i\ge-|S_1|$ is tight exactly on $K$.

(d) Apply (c) to the vertex $\{v\}$ of the
cube.

(e) If $[u,w]$ were an edge defined by $\langle a,x\rangle\le b$, then by (a) and (d) its only points in $V$ are
$u$ and $w$, while $\frac12\langle a,u'\rangle+\frac12\langle a,w'\rangle=\langle a,\frac12(u+w)\rangle=b$ forces
$u',w'\in\{u,w\}$, and thus, $\{u',w'\}=\{u,w\}$ since $u\ne w$.
\end{proof}

\subsection{Posets, ideals and distributive lattices}

Let $(P,\le)$ be a finite poset. We write $x<y$ if $x\le y$ and $x\ne y$, and $x\lessdot y$ ($y$ \emph{covers} $x$) if
$x<y$ and no $z$ satisfies $x<z<y$. The \emph{Hasse diagram} of $P$ is the graph of its cover relations. Elements $x,y$
are said to be \emph{comparable} if $x\le y$ or $y\le x$, and \emph{incomparable} (written $x\parallel y$) otherwise. A
\emph{chain} is a set of pairwise comparable elements and an \emph{antichain} a set of pairwise incomparable elements;
the \emph{width} $w(P)$ is the size of the largest antichain. A subset $Q\subseteq P$ is said to be \emph{connected} if the
comparability graph of the induced subposet $Q$ is connected; or in other words, if the Hasse diagram of the induced subposet
$Q$ is connected.

An \emph{order ideal} (or down-set) of $P$ is a subset $I$ such that if $x\in I$ and $y\le x$ then $y\in I$;  $ I $ can be the empty set $ \emptyset $ or or the complete poset $ P $. Dually, \emph{filters} are up-sets; so we can say that $I$ is an ideal if and only if $P\setminus I$ is a
filter. Let $S\subseteq P$ then, ${\downarrow}S=\{y\in P:y\le x\text{ for some }x\in S\}$ is the ideal generated by
$S$, and $\max(I)$ denotes the set of maximal elements of $I$. The maps $I\mapsto\max(I)$ and $S\mapsto{\downarrow}S$ are
mutually inverse bijections between ideals and antichains \cite[Section 3.1]{b29}. The set $J(P)$ of ideals, ordered by
inclusion, is a finite distributive lattice with meet $\cap$ and join $\cup$, and by Birkhoff's fundamental theorem
every finite distributive lattice arises in this way from a unique poset \cite[Theorem 3.4.1]{b29}. In $J(P)$,
$I\lessdot J$ if and only if $I\subseteq J$ and $|J\setminus I|=1$. A \emph{linear extension} of $P$ is a bijection $\sigma:\{1,\dots,n\}\to P$ $(n=|P|)$ such that $\sigma(i)<\sigma(j)$
implies $i<j$; we write $e(P)$ for their number. Linear extensions are in bijection with maximal chains
$\emptyset=I_0\lessdot I_1\lessdot\cdots\lessdot I_n=P$ of $J(P)$ via $I_k=\{\sigma(1),\dots,\sigma(k)\}$. Lastly,
$\hat P$ denotes $P$ with a new minimum $\hat0$ and a new maximum $\hat1$ adjoined.

\subsection{Finite abelian $p$-groups and automorphism orbit codes}

Let $p$ be a prime. For $x\in\Z/p^l\Z$ we write $\nu(x)\in\{0,1,\dots,l\}$ for its $p$-adic valuation: $\nu(0)=l$
and, for $x\ne0$, $\nu(x)=v$ if $x=up^v$ where $u$ is a unit. Every finite abelian $p$-group is isomorphic to a group
$\Apl$ as in~\eqref{eq:Apl} for a unique partition $\lambda=(\lambda_1\ge\lambda_2\ge\cdots\ge\lambda_r>0)$, called as its
\emph{type}. We write $\Dl=\{d_1>d_2>\cdots>d_t\}$ for the set of \emph{distinct} parts of $\lambda$, and $e_i$ for
the standard generator of the $i$-th summand, and for $d\in\Dl$ we let $e_{(d)}$ be the standard generator of the
\emph{first} summand of order $p^d$. The coordinate projections are $\pi_i:\Apl\to\Z/p^{\lambda_i}\Z$ and inclusions are $\iota_i:\Z/p^{\lambda_i}\Z\to\Apl$. An endomorphism $\phi$ of $\Apl$ is determined by its components
$\phi_{ji}=\pi_j\phi\iota_i\in\Hom(\Z/p^{\lambda_i}\Z,\Z/p^{\lambda_j}\Z)$.

The group $\Aut(\Apl)$ acts on $\Apl$ by evaluation, that is, $\phi\cdot a=\phi(a)$, and we write $\Apl/\Aut$ for the set of
orbits. For the cyclic group $G_\eta=\Z/p^\eta\Z$ the orbits are $ \cO_{p^t,\eta}=\{p^ta:\gcd(a,p)=1\}$, $0\le t\le\eta$, 
of sizes $\varphi(p^{\eta-t})$, where $\varphi$ is Euler's function (with $\cO_{p^\eta,\eta}=\{0\}$). In~\cite{b18},
a bit string $b_{p^t,\eta}$ of length $|\cO_{p^t,\eta}|$ is attached to each orbit, and the automorphism orbit codeword
$c_\eta$ of $G_\eta$ is a concatenation of these bit strings; for a partition $\lambda$ the tuple
$(c_{\lambda_1},\dots,c_{\lambda_r})$ is the automorphism
orbit code of~\cite{b18}, denoted by $\mathcal{H}_\lambda$ in~\cite{b19}, and the bit strings of all cyclic groups form the
poset $\mathcal{S}$ of~\cite{b19}. The following relation is basic.

\begin{definition}
\label{def:orbitcover}
Let $0\le t<\eta$ and $0\le l<\mu$. We say that the bit string $b_{p^t,\eta}$ \emph{orbit covers} $b_{p^l,\mu}$ if some
homomorphism $\Z/p^\eta\Z\to\Z/p^\mu\Z$ maps the orbit $\cO_{p^t,\eta}$ into the orbit $\cO_{p^l,\mu}$.
By \cite[Proposition 2.1]{b18} this happens if and only if $t\le l$ and $\eta-t\ge\mu-l$.
\end{definition}

The relation orbit cover is reflexive,
transitive and since it is restricted to nonzero orbits, it is also antisymmetric. It is therefore a partial order on the set of nonzero
cyclic orbits. This paper studies the convex geometry of the codes built on this poset.

\section{Code polytopes and the support order}\label{sec:codepoly}

Before moving on to orbit codes we prove the following three general facts about code polytopes, valid for binary
codes. The first computes the dimension of the code polytope of a linear code in terms of a generator matrix; the
second relates the cover relations of the support order of a code to the edges of its code polytope; and the third
decides when the orbit of a vector under a group of invertible matrices is a linear code. These results correct and
complete statements that are often used informally, and they serve as a reference point for the special behaviour of
orbit codes established later.

\subsection{The dimension of the polytope of a linear code}

For a linear code, the dimension of $\conv(\C)$ is not the length $n$, nor the dimension $k$: the repetition code
$\{000,111\}$ gives a segment of dimension $1$ in $\R^3$, while the Hamming code $\mathcal{H}_3$ gives a full
dimensional polytope in $\R^7$. The correct answer is the following:

\begin{theorem}\label{thm:dim}
Let $\C\subseteq\F_2^n$ be a linear code with generator matrix $G\in\F_2^{k\times n}$, with columns $g_1,\dots,g_n$.
Then, $ \dim(\conv(\C))=\bigl|\{g_j:1\le j\le n,\ g_j\ne\mathbf{0}\}\bigr| $, that is, the number of distinct nonzero columns of $G$. In particular, $\conv(\C)$ is full dimensional if and only if $G$ has no
zero column and no two equal columns, that is, if and only if the dual code $\C^\perp$ has minimum distance at
least~$3$.
\end{theorem}

\begin{proof}
Since $\mathbf{0}\in\C$, the affine hull of $\conv(\C)$ is the real linear span $W=\operatorname{span}_\R(\C)$, so we
must compute $\dim_\R W$. Identify $\R^n$ with the space of real functions on $\{1,\dots,n\}$. The map $m\mapsto mG$ is
a bijection from $\F_2^k$ onto $\C$, and the $j$-th coordinate of $mG$ is $m\cdot g_j$. Consider the real
$|\C|\times n$ matrix $M$ whose rows are the codewords; then $\dim W=\rank_\R M$, which also equals the dimension of the
column space of $M$. The $j$-th column of $M$ is the function
$ f_j:\F_2^k\to\R, \text{where} f_j(m)=[m\cdot g_j=1]=\tfrac12\bigl(1-\chi_{g_j}(m)\bigr), $ where $\chi_g(m)=(-1)^{m\cdot g}$ is the character of $\F_2^k$ attached to $g$ and $[\cdot]$ is the Iverson bracket. Clearly, equal columns of $G$ give equal $f_j$, and a zero column gives $f_j=0$. Let $g^{(1)},\dots,g^{(s)}$ be the distinct
nonzero columns. We claim that $f^{(1)},\dots,f^{(s)}$ are linearly independent over $\R$. Indeed, if
$\sum_ia_if^{(i)}=0$ then
$ \Bigl(\tfrac12\sum_ia_i\Bigr)\chi_{\mathbf{0}}-\tfrac12\sum_ia_i\chi_{g^{(i)}}=0. $

The characters $\chi_g$, $g\in\F_2^k$, are linearly independent functions on $\F_2^k$ since for $g\ne h$ the linear form
$m\mapsto m\cdot(g+h)$ is nonzero and takes the value $1$ on exactly half of $\F_2^k$, so $\sum_m\chi_g(m)\chi_h(m)=\sum_m(-1)^{m\cdot(g+h)}=0$, while $\sum_m\chi_g(m)^2=2^k$; taking the inner product, we see that the linear combination vanishes, so it is clear that the coefficient of $\chi_h$ is $0$. Since the $g^{(i)}$ are distinct and nonzero, the displayed relation holds only if all $a_i=0$. Thus, the column space of $M$ has dimension exactly $s$. For the final assertion, two columns $g_i=g_j$ $(i\ne j)$ give the weight-two dual codeword $e_i+e_j$, and a zero column gives a weight-one dual codeword. Conversely, a dual codeword of weight $1$ or $2$ forces a zero column or two equal columns.
\end{proof}

\begin{remark}\label{rem:kashyapdim}
Theorem~\ref{thm:dim} is equivalent to the dimension theorem recorded by Kashyap \cite[Theorem 2.1 and Corollary
2.2]{b15}, which states that $\dim P(\C)=|K|$ for a largest set $K\subseteq\supp(\C)$ of coordinates any two of which
are separated by some codeword, and that $P(\C)$ is full dimensional if and only if $d(\C^\perp)\notin\{1,2\}$. Indeed,
coordinate $j$ lies in $\supp(\C)$ if and only if $g_j\ne\mathbf{0}$ (some $m$ has $m\cdot g_j=1$), and coordinates
$i,j$ are separated by a codeword, that is, $m\cdot g_i\ne m\cdot g_j$ for some $m$, if and only if $g_i\ne g_j$. Therefore, a
largest such $K$ contains exactly one coordinate from each class of equal nonzero columns, and $|K|$ is the number of
distinct nonzero columns. The proof given above, via characters of $\F_2^k$, is different from the one in~\cite{b15}.
\end{remark}

\begin{example}\label{ex:hamming}
For the $[7,4,3]$ Hamming code the generator matrix has seven distinct nonzero columns (its dual, the simplex code, has
minimum distance $4$), so $\conv(\mathcal{H}_3)$ is a $7$-dimensional $0/1$-polytope with $16$ vertices. For the
$[2^m,m+1]$ that is, the first order Reed--Muller code, the columns of the standard generator matrix are the vectors $(1,v)$,
$v\in\F_2^m$, which are distinct and nonzero; thus $\conv(RM(1,m))$ is full dimensional in $\R^{2^m}$.
\end{example}

\subsection{Covers in the support order are edges}

The inclusion of supports defines a partial order on any code $\C\subseteq\F_2^n$: $\mathbf{c}\le\mathbf{c}'$ if
$\supp\mathbf{c}\subseteq\supp\mathbf{c}'$. We call $\mathbf{c}'$ a \emph{support cover} of $\mathbf{c}$ if
$\supp\mathbf{c}\subsetneq\supp\mathbf{c}'$ and there is no codeword $\mathbf{c}''$ such that $\supp\mathbf{c}\subsetneq\supp\mathbf{c}''\subsetneq\supp\mathbf{c}'$.

\begin{theorem}\label{thm:cover}
Let $\C\subseteq\F_2^n$ be any binary code. If $\mathbf{c}'$ is a support cover of $\mathbf{c}$ in $\C$, then
$[\mathbf{c},\mathbf{c}']$ is an edge of $\conv(\C)$. Or in general, for $\mathbf{c}\le\mathbf{c}'$ in $\C$, the set $
F(\mathbf{c},\mathbf{c}')=\conv\{\mathbf{c}''\in\C:\supp\mathbf{c}\subseteq\supp\mathbf{c}''\subseteq\supp\mathbf{c}'\} $
is a face of $\conv(\C)$.
\end{theorem}

\begin{proof}
Let $S_1=\supp\mathbf{c}$ and $S_0=\{1,\dots,n\}\setminus\supp\mathbf{c}'$, and let $K$ be the face of $[0,1]^n$ defined
by $x_i=1$ for $i\in S_1$ and $x_i=0$ for $i\in S_0$. By Lemma~\ref{lem:faces}-(c), we know that, $F=\conv(\C)\cap K$ is a face of $\conv(\C)$, and by Lemma~\ref{lem:faces}-(a),(d) its vertices are the codewords lying in $K$, which are exactly the
$\mathbf{c}''$ with $S_1\subseteq\supp\mathbf{c}''\subseteq\supp\mathbf{c}'$. This proves the second statement. If $\mathbf{c}'$ is a support cover of $\mathbf{c}$, the only such codewords are $\mathbf{c}$ and $\mathbf{c}'$, so
$F=[\mathbf{c},\mathbf{c}']$ is a one-dimensional face, that is, an edge.
\end{proof}

The converse of Theorem~\ref{thm:cover} is false in two different ways.

\begin{example}\label{ex:converse}
(i) \emph{Edges between incomparable codewords.} Consider the even weight code of length $3$,
$\C=\{000,110,101,011\}$, which we know is linear, and $\conv(\C)$ is a regular tetrahedron: all six pairs of codewords are edges.
In the support order, however, the three codewords of weight $2$ are pairwise incomparable, so the Hasse diagram of
$(\C,\le)$ consists of only the three edges joining $000$ to the codewords of weight two.

(ii) \emph{Edges between comparable
non-covers.} For $\C=\{000,100,111\}$ the polytope is a triangle, so $[000,111]$ is an edge although
$000<100<111$.
\end{example}

\begin{remark}\label{rem:minimal}
For linear codes the edges of $P(\C)$ are known exactly: $[\mathbf{c}_1,\mathbf{c}_2]$ is an edge if and only if
$\mathbf{c}_1+\mathbf{c}_2$ is a minimal codeword, that is, a nonzero codeword whose support contains the support of no
other nonzero codeword \cite[Theorem 4.1]{b15}. In Example~\ref{ex:converse}-(i) every nonzero codeword has weight $2$
and is minimal, which explains why the polytope is a tetrahedron. For linear codes, Theorem~\ref{thm:cover} is
consistent with this criterion: if $\mathbf{c}'$ is a support cover of $\mathbf{c}$ in a linear code, then
$\mathbf{c}+\mathbf{c}'$ is minimal. Indeed, $\supp(\mathbf{c}+\mathbf{c}')=\supp\mathbf{c}'\setminus\supp\mathbf{c}$; as if a nonzero codeword $\mathbf{e}$ had $\supp\mathbf{e}\subsetneq\supp(\mathbf{c}+\mathbf{c}')$, then
$\mathbf{c}+\mathbf{e}$ would be a codeword with
$\supp\mathbf{c}\subsetneq\supp(\mathbf{c}+\mathbf{e})=\supp\mathbf{c}\cup\supp\mathbf{e}\subsetneq\supp\mathbf{c}'$,
contradicting the cover property. The point of Theorem~\ref{thm:cover} is that it holds for arbitrary, in particular
non-linear, codes, to which the minimal codeword criterion does not apply: for the non-linear code of
Example~\ref{ex:converse}-(ii), $000+111$ is not even a codeword, yet $[000,111]$ is an edge.
\end{remark}

In particular the graph of $\conv(\C)$ coincides with the Hasse diagram of the support order only in special situations.
For the full cube $\C=\F_2^n$ they clearly coincide (as both are the $n$-cube graph). We shall see in
Corollary~\ref{cor:cubeonly} that for codes of order ideals the cube is the only case of coincidence. Note also
that the support order is not graded by Hamming weight in general (in Example~\ref{ex:converse}-(ii) the cover
$000\lessdot100$ raises the weight by $1$ and the cover $100\lessdot111$ raises the weight by $2$).

\subsection{When is an orbit a linear code?}

Let $\Gamma\le GL_n(\F_2)$ be a group of invertible matrices acting on row vectors, and let $\mathbf{v}\in\F_2^n$. The
\emph{orbit code} of $\mathbf{v}$ is $\Gamma\mathbf{v}=\{\mathbf{v}M:M\in\Gamma\}$; such codes are studied in network
coding~\cite{b30}, where $\F_2^n$ is replaced by a Grassmannian.

\begin{proposition}\label{prop:orbitnotlinear}
Let $\Gamma\le GL_n(\F_2)$, $\mathbf{v}\in\F_2^n\setminus\{\mathbf{0}\}$, and $W=\operatorname{span}_{\F_2}(\Gamma\mathbf{v})$. Then the following statements hold.
\begin{enumerate}[(a)]
\item $\Gamma\mathbf{v}$ is never a linear code.
\item $W$ is the smallest $\Gamma$-invariant linear code containing $\mathbf{v}$; it is the $\F_2\Gamma$-submodule of
$\F_2^n$ generated by $\mathbf{v}$.
\item $\Gamma\mathbf{v}\cup\{\mathbf{0}\}$ is a linear code if and only if $\Gamma$ acts transitively on
$W\setminus\{\mathbf{0}\}$.
\end{enumerate}
\end{proposition}

\begin{proof}
(a) Every $M\in\Gamma$ is invertible and $\mathbf{v}\ne\mathbf{0}$, so $\mathbf{0}\notin\Gamma\mathbf{v}$.

(b) Clearly, $W$ is a subspace. Now, for $M\in\Gamma$ and $\mathbf{w}=\sum_i\mathbf{v}M_i\in W$ we have, $\mathbf{w}M=\sum_i\mathbf{v}(M_iM)\in W$, so $W$ is invariant. Any invariant subspace containing $\mathbf{v}$ contains $\Gamma\mathbf{v}$, therefore it contains $W$.

(c) If $\Gamma$ is transitive on $W\setminus\{\mathbf{0}\}$ then clearly, $\Gamma\mathbf{v}=W\setminus\{\mathbf{0}\}$ and
$\Gamma\mathbf{v}\cup\{\mathbf{0}\}=W$. Conversely, if $\Gamma\mathbf{v}\cup\{\mathbf{0}\}$ is a subspace, then it is a
subspace containing $\Gamma\mathbf{v}$, so it contains $W$; since it is already contained in $W$, it equals $W$, so
$\Gamma\mathbf{v}=W\setminus\{\mathbf{0}\}$ which shows that $\Gamma$ is transitive there.
\end{proof}

\begin{example}\label{ex:singer}
Let $\alpha$ be a primitive element of $\F_{2^m}$ and identify $\F_{2^m}$ with $\F_2^m$. The cyclic group generated by
multiplication by $\alpha$ is transitive on nonzero vectors, so every orbit together with $\mathbf{0}$
is the whole space. At the other extreme, for $\Gamma$ the group of $3\times3$ permutation matrices and
$\mathbf{v}=100$, the orbit $\{100,010,001\}$ spans $\F_2^3$ but $\Gamma$ is not transitive on the seven nonzero
vectors, so the orbit with $\mathbf{0}$ is not linear.
\end{example}

\section{Linear representations of the automorphism action}\label{sec:linrep}

A natural first attempt to turn $\Aut(\Z/p^k\Z)$-orbits into linear codes is to write elements of $\Z/p^k\Z$ in base $p$
and to hope that automorphisms act by matrices on digit vectors. We show that this works only for a very small subgroup
of $\Aut(\Z/p^k\Z)$, and we then describe the representation that is equivariant.

\subsection{Digit vectors}

We know that every $x\in\{0,1,\dots,p^k-1\}$ has a unique expansion $x=\sum_{i=0}^{k-1}x_ip^i$ where $x_i\in\{0,\dots,p-1\}$;
so we write $\delta(x)=(x_0,\dots,x_{k-1})\in\F_p^k$ (this is the ``generating polynomial'' $a_12^0+a_22^1+a_32^2$ used
for $p=2$, $k=3$). The map $\delta:\Z/p^k\Z\to\F_p^k$ is a bijection but not a homomorphism when $k\ge2$, because of
carries. For a unit $u$ of $\Z/p^k\Z$, let $\mu_u(x)=ux$ and let $M_u$ be the $k\times k$ matrix over $\F_p$ whose
$i$-th column is $\delta(up^i)$, $0\le i\le k-1$. The linear map $\delta(x)\mapsto M_u\delta(x)$ agrees with $\mu_u$
on the digit vectors $\delta(p^i)$ of the powers of $p$; it represents $\mu_u$ if and only if
$M_u\delta(x)=\delta(ux)$ for every $x$, that is, if and only if $\delta\circ\mu_u\circ\delta^{-1}$ is $\F_p$-linear. In that case,
we say that $\mu_u$ is \emph{digit-linear}.

\begin{theorem}\label{thm:linear}
Let $k\ge2$ and let $u$ be a unit of $\Z/p^k\Z$. Then $\mu_u$ is digit-linear if and only if $u\equiv1\pmod{p^{k-1}}$.
Consequently, the digit-linear automorphisms form a subgroup of order $p$ of $\Aut(\Z/p^k\Z)$, namely
$\{1+jp^{k-1}:0\le j<p\}$. Also note that for $k=1$ every automorphism is digit-linear.
\end{theorem}

\begin{proof}
For $k=1$, $\delta$ is the identity of $\F_p$ and $\mu_u$ is multiplication by a scalar. So consider $k\ge2$.

Let $u=1+jp^{k-1}$. For $x\in\Z/p^k\Z$ we have $ux=x+jx_0p^{k-1}\pmod{p^k}$, since
$jp^{k-1}x\equiv jp^{k-1}x_0\pmod{p^k}$. Adding $jx_0p^{k-1}$ to $x$ changes only the top digit, replacing $x_{k-1}$ by
$x_{k-1}+jx_0\bmod p$ (a carry out of position $k-1$ disappears modulo $p^k$). Therefore,
$\delta(ux)=\delta(x)+jx_0\varepsilon_{k-1}$, where $\varepsilon_{k-1}$ is the last standard basis vector of $\F_p^k$,
which is an $\F_p$-linear function of $\delta(x)$. Now suppose that $L=\delta\circ\mu_u\circ\delta^{-1}$ is linear. We call a pair $(x,y)$ \emph{carry-free} if
$x_i+y_i\le p-1$ for $0\le i\le k-2$, and note that for a carry-free pair, $\delta(x+y)=\delta(x)+\delta(y)$ (that is, digit-wise sums
reduced modulo $p$ in position $k-1$). Also, if $(x,y)$ is carry-free, then
$
\delta(ux+uy)=\delta(u(x+y))=L(\delta(x+y))=L(\delta(x))+L(\delta(y))=\delta(ux)+\delta(uy),
$
and the equality $\delta(a+b)=\delta(a)+\delta(b)$ (in $\F_p^k$) holds if and only if no carry occurs out of positions
$0,\dots,k-2$ when $a$ and $b$ are added. (If no such carry occurs, the digits of $a+b$ are $a_i+b_i$ for $i\le k-2$ and $a_{k-1}+b_{k-1}\bmod p$ in position $k-1$, the carry out of position $k-1$ vanishing modulo $p^k$. If the first carry occurs out of position $i\le k-2$, then digit $i+1$ of $a+b$ is $a_{i+1}+b_{i+1}+1\bmod p$, which differs from
$a_{i+1}+b_{i+1}\bmod p$.) Thus,
\begin{equation}\label{eq:carryfree}
(x,y)\text{ carry-free}\ \text{which implies}\ (ux,uy)\text{ carry-free}.
\end{equation}
We write $u=\sum_iu_ip^i$, so $u_0\ne0$, and consider the following cases:

\emph{Case 1: $u_i\in\{0,1\}$ for $i\le k-2$.} Using induction on $c=1,\dots,p-1$ we show that
$\delta(cu)=(cu_0,\dots,cu_{k-2},*)$ with $cu_i\le p-1$ for $i\le k-2$. For $c=1$ this is clear. If it holds for
$c<p-1$, the pair $(c,1)$ is carry-free (as $c+1\le p-1$), so by~\eqref{eq:carryfree} the pair $(cu,u)$ is carry-free,
that is, $cu_i+u_i\le p-1$ for $i\le k-2$, and $\delta((c+1)u)$ has digits $(c+1)u_i$ in positions $i\le k-2$. Taking
$c=p-1$ gives $(p-1)u_i\le p-1$, so $u_i\le1$. In particular $u_0=1$. (For $p=2$ Case 1 is obvious.)

\emph{Case 2: $u_j=0$ for $1\le j\le k-2$.} Fix such $j$. The pair $(x,y)=(p-1,p^j)$ is carry-free, since its digit
vectors have disjoint supports. By Case 1, $\delta((p-1)u)$ has digit $(p-1)u_j$ in position $j$, and $\delta(p^ju)$
has digit $u_0=1$ in position $j$. By~\eqref{eq:carryfree} we need $(p-1)u_j+1\le p-1$, which forces $u_j=0$.

Cases 1 and 2 give $u=1+u_{k-1}p^{k-1}$, as claimed. Also note that the set $\{1+jp^{k-1}\}$ is the kernel of the reduction map
$(\Z/p^k\Z)^\times\to(\Z/p^{k-1}\Z)^\times$, thus a subgroup of order $p$.
\end{proof}

\begin{example}\label{ex:z8}
Let us consider $\Z/8\Z$ $(p=2,\ k=3)$. We claim that only $\mu_1$ and $\mu_5$ are digit-linear. With columns $\delta(u),\delta(2u),\delta(4u)$
we get
\[ M_3=\begin{pmatrix}1&0&0\\1&1&0\\0&1&1\end{pmatrix},\quad
M_5=\begin{pmatrix}1&0&0\\0&1&0\\1&0&1\end{pmatrix},\quad
M_7=\begin{pmatrix}1&0&0\\1&1&0\\1&1&1\end{pmatrix}. \]
For the seed $x=5$ these matrices happen to give $M_u\delta(5)=\delta(5u)$ for all $u$, and the resulting set
$\{100,110,101,111\}$ is the set of digit vectors of the units $\{1,3,5,7\}$, that is, of the orbit of $5$. However, 
$M_3\delta(3)=M_3(1,1,0)^T=(1,0,1)^T=\delta(5)$ while $3\cdot3=1$, and $M_7\delta(3)=(1,0,0)^T=\delta(1)$ while
$7\cdot3=5$. Moreover $M_3^2=M_5$ whereas $3^2=1$, so $u\mapsto M_u$ is not a group homomorphism. The digit vectors
therefore do not give a linear representation of $\Aut(\Z/8\Z)$, and the orbit $\{100,110,101,111\}$ is not a linear
code (Proposition~\ref{prop:orbitnotlinear}-(a)), also note that its span is $\F_2^3$.
\end{example}

\subsection{The permutation module}

The representation that is equivariant for every group action is the permutation module. Let a finite group $\Gamma$
act on a finite set $X$ and let $\F_2^X$ be the space of functions $X\to\F_2$, on which $\Gamma$ acts by permuting
coordinates: $(M\cdot\mathbf{c})(x)=\mathbf{c}(M^{-1}x)$. A code $\C\subseteq\F_2^X$ is said to be $\Gamma$-invariant if
$M\cdot\C=\C$ for all $M\in\Gamma$. The following statement is the correct form of the principle that the columns of a
generator matrix of an orbit code are determined by orbit representatives.

\begin{proposition}\label{prop:invariant}
Let $\Gamma$ act on $X$ with orbits $X_1,\dots,X_s$, and let $\boldsymbol{\chi}_{X_j}\in\F_2^X$ be their indicator
vectors. Then he following statements hold.
\begin{enumerate}[(a)]
\item The space $(\F_2^X)^\Gamma$ of $\Gamma$-fixed vectors is the linear code with basis
$\boldsymbol{\chi}_{X_1},\dots,\boldsymbol{\chi}_{X_s}$ and its dimension is the number of orbits.
\item If $\C\subseteq(\F_2^X)^\Gamma$ is a linear code of fixed vectors and $G$ is any generator matrix of $\C$, then the
columns of $G$ indexed by $x$ and $x'$ coincide whenever $x,x'$ lie in the same orbit. In particular $G$ is determined
by its columns indexed by a set of orbit representatives.
\end{enumerate}
\end{proposition}

\begin{proof}
(a) We know that a vector $\mathbf{c}$ is fixed if and only if $\mathbf{c}(Mx)=\mathbf{c}(x)$ for all $M,x$, that is, $\mathbf{c}$ is
constant on orbits; these vectors are exactly the sums $\sum_ja_j\boldsymbol{\chi}_{X_j}$, and the indicators of
disjoint nonempty sets are linearly independent.

(b) Each row of $G$ is a codeword, therefore constant on orbits, so all
its entries in positions $x,x'$ of the same orbit agree.
\end{proof}

For $\Gamma=\Aut(\Apl)$ acting on $X=\Apl$, the dimension of the fixed code equals the number of orbits, which we
compute in Theorem~\ref{thm:count}. The rest of the paper replaces the coordinates indexed by elements by
coordinates indexed by the \emph{cyclic orbits} (the bit strings of~\cite{b18}), which leads to codes whose length is
linear rather than exponential in the size of $\lambda$.

\section{Orbits of $\Aut(\Apl)$ and order ideals}\label{sec:orbits}

This section is about the description of orbits of the full automorphism group $\Aut(\Apl)$ on $\Apl$ in terms of the orbit
cover relation. We first discuss the fundamental poset $\Pl$, whose elements are the nonzero cyclic orbits ordered by
orbit cover, and prove a result on homomorphisms between cyclic $p$-groups. We then show that each element of $\Apl$
determines an order ideal
of $\Pl$, that two elements lie in the same orbit exactly when they determine the same ideal, and that inclusion of
ideals corresponds to degeneration of orbits. This allows us to define the orbit code $\C_\lambda$ and the
representative code $\mathcal{R}_\lambda$, which are the main objects of study in the rest of the paper.

\subsection{The fundamental poset}

\begin{definition}\label{def:Pl}
For a partition $\lambda$ with set of distinct parts $\Dl$, let
\[
\Pl=\{(v,l):l\in\Dl,\ 0\le v\le l-1\}, \quad \text{where}\ (v',l')\preceq(v,l)\ \text{if and only if}\ v'\ge v\ \text{ and }\ l'-v'\le l-v.
\]
\end{definition}

The element $(v,l)$ stands for the nonzero cyclic orbit $\cO_{p^v,l}$, that is, for the bit string $b_{p^v,l}$
of~\cite{b18}, thus by Definition~\ref{def:orbitcover}, $(v',l')\preceq(v,l)$ if and only if $b_{p^v,l}$ orbit covers
$b_{p^{v'},l'}$. The number $l-v$ is the exponent of the order of $p^v$ in $\Z/p^l\Z$. The relation $\preceq$ is clearly
reflexive and transitive, and it is antisymmetric as $(v',l')\preceq(v,l)\preceq(v',l')$ implies $v=v'$ and $l-v=l'-v'$,
thus $l=l'$. The poset $\Pl$ was introduced by Dutta and Prasad~\cite{b9} (the ``fundamental poset''). Note that it
depends only on $\Dl$, not on the multiplicities of the parts, and not on $p$. We write
$n_\lambda=|\Pl|=\sum_{d\in\Dl}d$.

\begin{lemma}\label{lem:cyclicmaps}
Let $0\le v<l$ and $0\le v'<l'$. Then the following statements hold.
\begin{enumerate}[(a)]
\item There is a homomorphism $\psi:\Z/p^l\Z\to\Z/p^{l'}\Z$ with $\psi(p^v)=p^{v'}$ if and only if
$(v',l')\preceq(v,l)$.
\item For every homomorphism $\psi:\Z/p^l\Z\to\Z/p^{l'}\Z$ and every $x$ with $\nu(x)=v<l$ and $\psi(x)\ne0$, one has
$(\nu(\psi(x)),l')\preceq(v,l)$.
\item For $x,y\in\Z/p^l\Z$ with $x+y\ne0$, $(\nu(x+y),l)\preceq(\nu(x),l)$ or $(\nu(x+y),l)\preceq(\nu(y),l)$ (where the
term with $x=0$ or $y=0$ is omitted).
\end{enumerate}
\end{lemma}

\begin{proof}
A homomorphism $\psi$ is determined by $c=\psi(1)\in\Z/p^{l'}\Z$, and $c$ defines a homomorphism if and only if
$p^lc=0$, that is $\nu(c)\ge l'-l$ (this condition is empty if $l'\le l$).

(a) If $(v',l')\preceq(v,l)$, put
$c=p^{v'-v}$; then $\nu(c)=v'-v\ge l'-l$ because $l-v\ge l'-v'$, and $\psi(p^v)=p^{v'}$. Conversely, if
$\psi(p^v)=p^vc=p^{v'}$ with $v'<l'$, then $\min(v+\nu(c),l')=v'$, so $v+\nu(c)=v'$; thus $v'\ge v$ and
$l'-v'=l'-v-\nu(c)\le l'-v-(l'-l)=l-v$.

(b) We write $x=up^v$ with $u$ a unit. Then $\psi(x)=up^vc$ and
$w:=\nu(\psi(x))=v+\nu(c)<l'$. Thus $w\ge v$, and $l'-w=l'-v-\nu(c)\le l-v$ when $\nu(c)\ge l'-l$, which is always true.

(c) $\nu(x+y)\ge\min(\nu(x),\nu(y))$, and in a fixed $\Z/p^l\Z$ the elements $(w,l)$ form a chain in which larger $w$ is
smaller in $\preceq$.
\end{proof}

For $a=(a_1,\dots,a_r)\in\Apl$ we put
$ S(a)=\{(\nu(a_i),\lambda_i):a_i\ne0\}\subseteq\Pl $ and $ I(a)={\downarrow}S(a)\in J(\Pl).$
Thus $I(a)=\emptyset$ if and only if $a=0$. For an ideal $I$ of $\Pl$ we define the \emph{canonical element}
$a_I=\sum_{(v,l)\in\max(I)}p^v\,e_{(l)}\in\Apl.$
This is well defined: two elements $(v,l),(v',l)$ with the same second coordinate are comparable, so the antichain
$\max(I)$ contains at most one element with second coordinate $l$, and the summands $p^ve_{(l)}$ lie in distinct
summands of $\Apl$. Clearly, $S(a_I)=\max(I)$ and $I(a_I)=I$.

\subsection{The orbit theorem}

\begin{theorem} \label{thm:orbits}
Let $\lambda$ be a partition and $p$ a prime. Then the following statements hold.
\begin{enumerate}[(a)]
\item For every $\phi\in\operatorname{End}(\Apl)$ and $a\in\Apl$, $I(\phi(a))\subseteq I(a)$.
\item Two elements $a,b\in\Apl$ lie in the same $\Aut(\Apl)$-orbit if and only if $I(a)=I(b)$.
\item The map $\cO\mapsto I(\cO)$ is a bijection from $\Apl/\Aut$ onto $J(\Pl)$, with inverse
$I\mapsto\Aut(\Apl)\cdot a_I$. In particular the number of orbits is $|J(\Pl)|$, which does not depend on $p$.
\item For $a,b\in\Apl$ one has $b\in\operatorname{End}(\Apl)\cdot a$ if and only if
$I(b)\subseteq I(a)$.
\item For every ideal $I$, the set $A_I=\{b\in\Apl:I(b)\subseteq I\}$ is a fully invariant subgroup of $\Apl$, equal to
$\operatorname{End}(\Apl)\cdot a_I$, and $I\subseteq J$ if and only if $A_I\subseteq A_J$.
\end{enumerate}
\end{theorem}

\begin{proof}
(a) Let $b=\phi(a)$, so $b_j=\sum_i\phi_{ji}(a_i)$. Suppose $b_j\ne0$. By Lemma~\ref{lem:cyclicmaps}-(c) applied
repeatedly, the point $(\nu(b_j),\lambda_j)$ lies below $(\nu(\phi_{ji}(a_i)),\lambda_j)$ for some $i$ with
$\phi_{ji}(a_i)\ne0$; then $a_i\ne0$, and by Lemma~\ref{lem:cyclicmaps}-(b) this point lies below
$(\nu(a_i),\lambda_i)\in S(a)$. Therefore, $S(b)\subseteq{\downarrow}S(a)$ and $I(b)\subseteq I(a)$.

(b) If $b=\phi(a)$ with $\phi$ an automorphism, (a) applied to $\phi$ and $\phi^{-1}$ gives $I(a)=I(b)$. For the
converse we show that every $a$ lies in the orbit of $a_{I(a)}$, using three kinds of automorphisms.

\emph{Diagonal scalings.} If $u_i$ is a unit of $\Z/p^{\lambda_i}\Z$, the map multiplying the $i$-th coordinate by
$u_i$ is an automorphism. Applying such maps we may assume that $a_i=p^{\nu(a_i)}$ for every $a_i\ne0$.

\emph{Transvections.} Let $i\ne j$ and $\psi\in\Hom(\Z/p^{\lambda_j}\Z,\Z/p^{\lambda_i}\Z)$. Put
$\tau=\mathrm{id}+\iota_i\psi\pi_j$. Since $\pi_j\iota_i=0$ for $i\ne j$,
$(\mathrm{id}-\iota_i\psi\pi_j)(\mathrm{id}+\iota_i\psi\pi_j)=\mathrm{id}-\iota_i\psi(\pi_j\iota_i)\psi\pi_j=\mathrm{id}$,
so $\tau$ is an automorphism; it changes only the $i$-th coordinate, $a_i\mapsto a_i+\psi(a_j)$. Suppose $a_i,a_j\ne0$
and $(\nu(a_i),\lambda_i)\preceq(\nu(a_j),\lambda_j)$. By Lemma~\ref{lem:cyclicmaps}-(a) there is $\psi_0$ with
$\psi_0(p^{\nu(a_j)})=p^{\nu(a_i)}$; taking $\psi=-\psi_0$, the transvection $\tau$ replaces $a_i$ by $0$ and leaves the
other coordinates unchanged. Since the removed point lies below the remaining point $(\nu(a_j),\lambda_j)$, the ideal
${\downarrow}S(a)$ is unchanged. Repeating, we reach an element (in the orbit of $a$) whose points
$(\nu(a_i),\lambda_i)$, over the nonzero coordinates, are pairwise incomparable and pairwise distinct; they form the
antichain $\max(I(a))$.

\emph{Permutations.} Permuting summands of equal order is an automorphism. Since the antichain contains at most one
point with a given part $l$, we can move each nonzero coordinate $p^v$ with part $l$ into the summand of $e_{(l)}$. The result is $a_{I(a)}$. Thus $I(a)=I(b)$ implies that $a$ and $b$ are both in the orbit of $a_{I(a)}=a_{I(b)}$.

(c) By (b) the map is well defined and injective, and it is also surjective, since $I(a_I)=I$.

(d) If $b=\phi(a)$ then $I(b)\subseteq I(a)$ (by (a)). Conversely, let $J=I(b)\subseteq I=I(a)$. For each
$y=(v',l')\in\max(J)$ we choose $x(y)=(v,l)\in\max(I)$ with $y\preceq x(y)$ (possible since $J\subseteq I={\downarrow}\max(I)$),
and choose by Lemma~\ref{lem:cyclicmaps}-		(a) a homomorphism $\psi_y:\Z/p^l\Z\to\Z/p^{l'}\Z$ with
$\psi_y(p^v)=p^{v'}$. Let $k(l)$ denote the index of the summand generated by $e_{(l)}$ and define
$ \phi=\sum_{y\in\max(J)}\iota_{k(l')}\,\psi_y\,\pi_{k(l)}\in\operatorname{End}(\Apl). $
The $k(l)$-th coordinate of $a_I$ is $p^v$ (the unique element of $\max(I)$ with part $l$ is $x(y)$), so
$\phi(a_I)=\sum_yp^{v'}e_{(l')}=a_J$; here the parts $l'$ of distinct $y\in\max(J)$ are distinct, so clearly, no two terms land
in the same summand. By (b) choose $\alpha,\beta\in\Aut(\Apl)$ with $a=\beta(a_I)$ and $b=\alpha(a_J)$; then
$b=\alpha\phi\beta^{-1}(a)\in\operatorname{End}(\Apl)\cdot a$.

(e) If $b,b'\in A_I$ then every nonzero coordinate of $b+b'$ has, by Lemma~\ref{lem:cyclicmaps}-(c), a point below a
point of $S(b)\cup S(b')$, so $I(b+b')\subseteq I(b)\cup I(b')\subseteq I$; also $0\in A_I$, and $A_I$ is closed under
negation since $I(-b)=I(b)$. By (a), $A_I$ is stable under all endomorphisms. By (d),
$A_I=\{b:I(b)\subseteq I(a_I)\}=\operatorname{End}(\Apl)\cdot a_I$. Finally, $I\subseteq J$ implies $A_I\subseteq A_J$, and
conversely $a_I\in A_I\subseteq A_J$ implies $I=I(a_I)\subseteq J$.
\end{proof}

\begin{remark}\label{rem:history}
Theorem~\ref{thm:orbits}-(c),(d) is due to Dutta and Prasad~\cite{b9}, who identify the poset of orbits under degeneration
with $J(\Pl)$ The description of orbits goes back to Miller~\cite{b21} and Birkhoff~\cite{b5}, and canonical
representatives were also obtained by Schwachh\"ofer and Stroppel~\cite{b27}. In the language of orbit codes, the
correspondence between orbits and ideals generated by bit strings was established by Mesnager and Raja \cite[Theorem 3.1
and Corollary 3.3]{b19}, whose proof also reduces an element to canonical form by automorphisms that clear one
coordinate at a time, as in the transvection case above. We have included complete details, including the degeneration
statement (d) and the description (e) of the subgroups $A_I$, because the rest of the paper depends on them as the
reduction is an algorithm that computes the orbit of a given element in $O(r^2)$ group operations. For $r=1$,
Theorem~\ref{thm:orbits}-(a) and Lemma~\ref{lem:cyclicmaps} recover \cite[Proposition 2.1]{b18}.
\end{remark}

\begin{remark}\label{rem:signature}
The subgroups $A_I$ of Theorem~\ref{thm:orbits}-(e) are the signature codes of~\cite{b19}. If $m_l$ denotes the number
of parts of $\lambda$ equal to $l$, then $ |A_I|=p^{\sum_{(v,l)\in I}m_l},$ which is \cite[Theorem 4.1]{b19}. Also, $b\in A_I$ if and only if every coordinate $b_i$ with $\lambda_i=l$ lies in the
subgroup $p^w\Z/p^l\Z$, where $w$ is the smallest $v$ with $(v,l)\in I$ (and $b_i=0$ if there is no such $v$); this
subgroup has $p^{|I\cap\{(v,l):0\le v<l\}|}$ elements because $I$ meets the chain $\{(v,l)\}$ in an initial segment. The
orbit of $a_I$ consists of the elements of $A_I$ lying in no $A_J$ with $J\subsetneq I$, and its size is the polynomial
in $p$ given in \cite[Theorem 4.2 and equation (7)]{b19} (see also~\cite{b9}).
\end{remark}

\begin{example}\label{ex:cyclic}
Let $\lambda=(k)$. Then clearly $\Pl$ is the chain $(k-1,k)\prec(k-2,k)\prec\cdots\prec(0,k)$ and its $k+1$ ideals are the
initial segments. The ideal of $x\in\Z/p^k\Z$ with $\nu(x)=v<k$ is given as $\{(w,k):w\ge v\}$, so the orbits are
$\cO_{p^v,k}$, $0\le v\le k$, as expected. For $\Z/8\Z$, ordering coordinates as $\bigl((2,3),(1,3),(0,3)\bigr)$ the
orbits $\{0\},\{4\},\{2,6\},\{1,3,5,7\}$ receive the vectors $000,100,110,111$.
\end{example}

\begin{example}\label{ex:31}
Let $\lambda=(3,1)$, so $\Pl=\{(2,3),(1,3),(0,3),(0,1)\}$. Here $(2,3)$ is the minimum, $(0,3)$ the maximum, and
$(1,3)\parallel(0,1)$, that is, both lying strictly between. Table~\ref{tab:31} lists the six orbits for $p=2$ and $p=3$ (here
$|\Aut(\Apl)|=16$ and $324$ respectively). The orbit sizes are polynomials in $p$, as proved in~\cite{b9} and
\cite[Theorem 4.2]{b19} (Remark~\ref{rem:signature}).
\end{example}

\begin{table}[ht]
\centering
\begin{tabular}{llccc}
\toprule
ideal $I$ & $\max(I)$ & $a_I\in\Z/p^3\Z\oplus\Z/p\Z$ & $|\cO|$ for $p=2$ & $|\cO|$ for $p=3$\\
\midrule
$\emptyset$ & $\emptyset$ & $(0,0)$ & 1 & 1\\
$\{(2,3)\}$ & $(2,3)$ & $(p^2,0)$ & 1 & 2\\
$\{(2,3),(1,3)\}$ & $(1,3)$ & $(p,0)$ & 2 & 6\\
$\{(2,3),(0,1)\}$ & $(0,1)$ & $(0,1)$ & 2 & 6\\
$\{(2,3),(1,3),(0,1)\}$ & $(1,3),(0,1)$ & $(p,1)$ & 2 & 12\\
$\Pl$ & $(0,3)$ & $(1,0)$ & 8 & 54\\
\midrule
 & & total & 16 & 81\\
\bottomrule
\end{tabular}
\caption{The Aut-orbits of $\Z/p^3\Z\oplus\Z/p\Z$.}\label{tab:31}
\end{table}

\subsection{Orbit codes}

\begin{definition}\label{def:orbitcode}
Fix a linear order of $\Pl$ and identify $\F_2^{\Pl}$ with $\F_2^{n_\lambda}$. The \emph{orbit code} of $\Apl$ is $ \C_\lambda=\{\boldsymbol{\chi}_{I(a)}:a\in\Apl\}=\{\boldsymbol{\chi}_I:I\in J(\Pl)\}\subseteq\F_2^{n_\lambda}, $
where $\boldsymbol{\chi}_I$ is the characteristic vector of $I$. The codeword of an orbit $\cO$ is
$\boldsymbol{\chi}_{I(\cO)}$. The \emph{representative code} is $\mathcal{R}_\lambda=\{\boldsymbol{\chi}_{\max(I)}:I\in
J(\Pl)\}$ and the codeword $\boldsymbol{\chi}_{\max(I)}$ records the positions of the nonzero coordinates of the canonical
representative $a_I$ (with $(v,l)$ meaning ``the summand $e_{(l)}$, with valuation $v$'').
\end{definition}

The coordinate $(v,l)$ of $\boldsymbol{\chi}_{I(a)}$ is the bit which tells us whether some component of $a$ orbit covers the
cyclic orbit $\cO_{p^v,l}$ or in the language of~\cite{b18} it is the bit attached to the bit string $b_{p^v,l}$. By
Theorem~\ref{thm:orbits}, $\C_\lambda$ has one codeword per $\Aut(\Apl)$-orbit, codewords of distinct orbits are
distinct, and the Hamming distance between the codewords of two orbits is $|I\triangle J|$.

\begin{remark}\label{rem:codes1819}
In~\cite{b18} the letter $\C_\lambda$ denotes the tuple $(c_{\lambda_1},\dots,c_{\lambda_r})$ of automorphism orbit
codewords, which are viewed in~\cite{b19} as the induced subposet $\mathcal{H}_\lambda$ of the poset $\mathcal{S}$ of bit strings;
the ideals of $\mathcal{H}_\lambda$ generated by the bit strings of the coordinates of an element $a$ correspond to the
orbit of $a$ \cite[Thm.~3.1, Cor.~3.3]{b19}. The poset $\Pl$ is obtained from $\mathcal{H}_\lambda$ by deleting the bit
strings of the zero orbits and identifying the bit strings attached to equal parts of $\lambda$, and under this
identification the ideal generated by the bit strings of $a$ becomes $I(a)$. Thus the code $\C_\lambda$ of
Definition~\ref{def:orbitcode} records, for every orbit, the ideal of~\cite{b19} attached to it, as a binary vector of
fixed length $n_\lambda$. To avoid confusion we stress that in this paper $\C_\lambda$ always denotes this code of
characteristic vectors.
\end{remark}

\begin{remark}\label{rem:varlength}
In~\cite{b18} each cyclic orbit $\cO_{p^v,l}$ is represented by a bit string $b_{p^v,l}$ of length $|\cO_{p^v,l}|$, so it is clear
that automorphism orbit codewords have variable length. Correspondingly, one may expand the code $\C_\lambda$ by
repeating coordinates. Let $m:\Pl\to\Z_{>0}$ be any multiplicity function and let $E_m:\R^{\Pl}\to\R^{\sum m}$ repeat
the coordinate $x$ exactly $m(x)$ times. Then $E_m$ is an injective linear map which maps $\{0,1\}$-vectors to
$\{0,1\}$-vectors, so $\conv(E_m\C_\lambda)=E_m(\conv\C_\lambda)$ is affinely isomorphic to $\conv(\C_\lambda)$, that is, all face
numbers, the graph and the normalised volume are the same, and Hamming distances become weighted distances
$\sum_{x\in I\triangle J}m(x)$. The convex geometry developed below is therefore intrinsic to the orbit structure and
does not depend on the chosen bit lengths.
\end{remark}

\begin{proposition}\label{prop:arbitrary}
Let $A=\bigoplus_pA_p$ be a finite abelian group with Sylow subgroups $A_p\cong A_{(p,\lambda^{(p)})}$. Then
$\Aut(A)=\prod_p\Aut(A_p)$, the $\Aut(A)$-orbits are the products of $\Aut(A_p)$-orbits, and the orbit code of $A$,
defined on the disjoint union $P=\bigsqcup_pP_{\lambda^{(p)}}$, is $\{\boldsymbol{\chi}_I:I\in J(P)\}$. Also note that its code
polytope is the product $\prod_p\conv(\C_{\lambda^{(p)}})$.
\end{proposition}

\begin{proof}
We know that every endomorphism maps $A_p$ into $A_p$ (that is, elements of $p$-power order go to elements of $p$-power order), so
$\operatorname{End}(A)=\prod_p\operatorname{End}(A_p)$ and $\Aut(A)=\prod_p\Aut(A_p)$. Thus the orbit of $(a_p)_p$ is
$\prod_p\Aut(A_p)a_p$. Ideals of a disjoint union are unions of ideals of the components, and characteristic vectors
concatenate, so the code is the product of the codes and its convex hull is the product of convex hulls.
\end{proof}

\section{The planar model of $\Pl$}\label{sec:planar}

To compute invariants of orbit codes we need a concrete description of the poset $\Pl$. In this section we embed $\Pl$
into the integer lattice $\Z^2$ with the product order, where each distinct part of $\lambda$ contributes one diagonal
of lattice points. Doing so, comparability of elements becomes a simple inequality between coordinates, and we use
it to determine the minimum and maximum of $\Pl$, its width, the number of its order ideals (that is, the number of
$\Aut(\Apl)$-orbits) and all its cover relations. The following change of coordinates makes all computations in $\Pl$ clear. For $(v,l)\in\Pl$ we put
$ \theta(v,l)=(s,h)=(-v,\ l-v)\in\Z^2. $
Thus $h$ is the exponent of the order of the cyclic orbit and $-s$ its valuation. Give $\Z^2$ the product order
$(s',h')\le(s,h) $ if and only if $ s'\le s,\ h'\le h$.

\begin{proposition}\label{prop:planar}
$\theta$ is an isomorphism of $\Pl$ onto the induced subposet
\[
\Pi_D=\{(s,h)\in\Z^2:\ s\le0,\ h\ge1,\ h-s\in D\},\qquad D=\Dl,
\]
of $(\Z^2,\le)$. The points with $h-s=d$ form the diagonal $\Delta_d=\{(s,s+d):1-d\le s\le0\}$, a chain of $d$
elements. Moreover,
\begin{enumerate}[(a)]
\item For $x=(s,s+l)\in\Delta_l$ and $y=(t,t+m)\in\Delta_m$ with $l>m$: $y\le x $ if and only if $ t\le s$;
$x\le y $ if and only if $ t\ge s+(l-m)$; and $x\parallel y $ if and only if $ s<t<s+(l-m)$. In particular two incomparable elements lie on diagonals
whose indices differ by at least $2$.
\item $\Pl$ has a unique minimum $\hat m=(1-d_1,1)$, corresponding to $(d_1-1,d_1)$, and a unique maximum
$\hat M=(0,d_1)$, corresponding to $(0,d_1)$, where $d_1=\lambda_1$ is the largest part.
\item $\Pl$ has order dimension at most $2$.
\end{enumerate}
\end{proposition}

\begin{proof}
$(v',l')\preceq(v,l)$ means $-v'\le-v$ and $l'-v'\le l-v$, that is, \ $\theta(v',l')\le\theta(v,l)$. The conditions
$0\le v\le l-1$ translate to $s\le0$ and $h\ge1$, and $l=h-s$.

(a) $y\le x$ if and only if $t\le s$ and $t+m\le s+l$; the second
inequality follows from the first since $m<l$. $x\le y$ if and only if $s\le t$ and $s+l\le t+m$, that is, \ $t\ge s+(l-m)$, which
implies $s\le t$.

(b) For every $(s,h)\in\Pi_D$ on $\Delta_d$ we have $s\ge1-d\ge1-d_1$ and $h\ge1$, so
$\hat m\le(s,h)$; and $s\le0$, $h=s+d\le d\le d_1$, so $(s,h)\le\hat M$.

(c) The product order on $\Z^2$ is the
intersection of two linear orders.
\end{proof}

\begin{figure}[ht]
\centering
\begin{tikzpicture}[scale=0.75]
  \draw[step=1,gray!35,thin] (-4,1) grid (0,5);
  \draw[->] (-4.3,0.6) -- (0.8,0.6) node[right] {$s=-v$};
  \draw[->] (-4.3,0.6) -- (-4.3,5.6) node[above] {$h=l-v$};
  % diagonals
  \draw[blue,thick] (-4,1) -- (0,5);
  \draw[red,thick] (-2,1) -- (0,3);
  % vertical covers V
  \draw[dashed] (-2,1) -- (-2,3);
  \draw[dashed] (-1,2) -- (-1,4);
  \draw[dashed] (0,1) -- (0,3);
  \draw[dashed] (0,3) -- (0,5);
  % horizontal covers H
  \draw[dotted,thick] (-4,1) -- (-2,1);
  \draw[dotted,thick] (-2,1) -- (0,1);
  \draw[dotted,thick] (-3,2) -- (-1,2);
  \draw[dotted,thick] (-2,3) -- (0,3);
  \foreach \s in {-4,...,0} \fill[blue] (\s,\s+5) circle (2.5pt);
  \foreach \s in {-2,...,0} \fill[red] (\s,\s+3) circle (2.5pt);
  \fill[green!50!black] (0,1) circle (2.5pt);
  \node[blue] at (-4.4,1.5) {$\Delta_5$};
  \node[red] at (-2.45,1.5) {$\Delta_3$};
  \node[green!50!black,right] at (0,1) {$\Delta_1$};
\end{tikzpicture}
\caption{The planar model of $P_{(5,3,1)}$. Solid lines: covers along diagonals; dashed: vertical covers $V$; dotted:
horizontal covers $H$ (cf.\ Theorem~\ref{thm:covers}). The point $(-4,1)$ is the minimum and $(0,5)$ the maximum.
There are $14$ covers, $18$ ideals (orbits) and the width is $3$, attained by $\{(-2,3),(-1,2),(0,1)\}$.}
\label{fig:planar}
\end{figure}
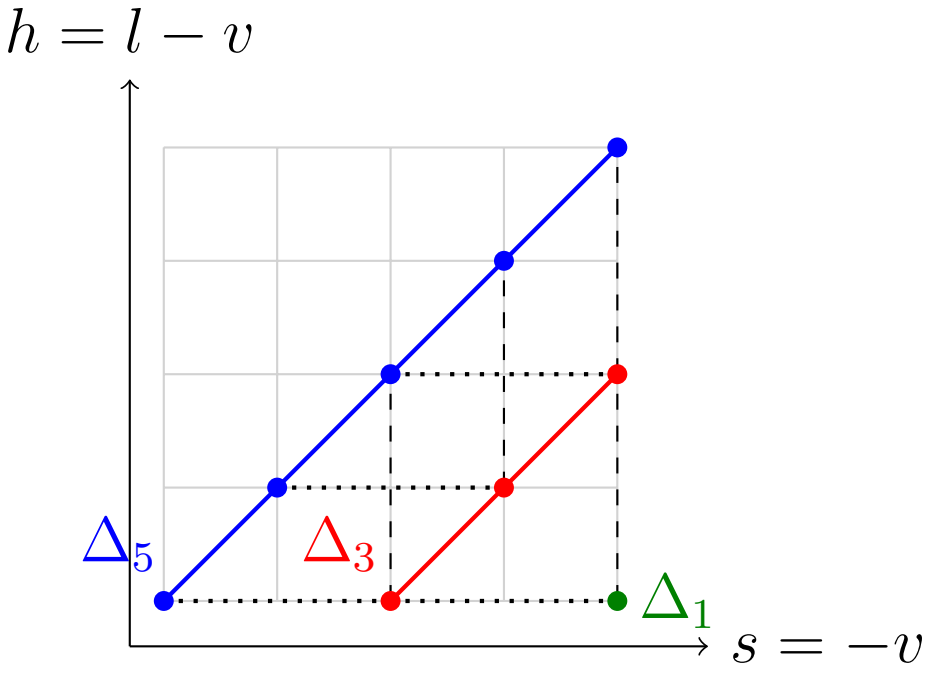

\subsection{Width and antichains}

Call a set $S\subseteq D$ \emph{$2$-separated} if any two distinct elements of $S$ differ by at least $2$, and let
$\omega(D)$ be the size of a largest $2$-separated subset of $D$.

\begin{theorem}\label{thm:width}
The width of $\Pl$ is $\omega(\Dl)$. Equivalently, the canonical representative of every orbit of $\Aut(\Apl)$ has at
most $\omega(\Dl)$ nonzero coordinates, and this bound is attained. In particular $\Pl$ is a chain if and only if
$\Dl\subseteq\{\lambda_1,\lambda_1-1\}$.
\end{theorem}

\begin{proof}
Since each diagonal is a chain, so an antichain meets each diagonal at most once, and by
Proposition~\ref{prop:planar}-(a) the diagonals met clearly form a $2$-separated set. Conversely, let
$S=\{l_1>l_2>\cdots>l_q\}$ be $2$-separated and put $x_k=(k-q,\ k-q+l_k)$, $k=1,\dots,q$. Then $x_k\in\Delta_{l_k}$
because $1-l_k\le k-q\le0$ (indeed $l_k\ge l_q+2(q-k)\ge1+(q-k)$), and for $k<j$ we have $s(x_k)=k-q<j-q=s(x_j)$ and
$s(x_j)-s(x_k)=j-k<2(j-k)\le l_k-l_j$, so $x_k\parallel x_j$ by Proposition~\ref{prop:planar}-(a). The statement about
representatives follows from $S(a_I)=\max(I)$, an antichain, and the last statement from the fact that $\omega(D)=1$
exactly when no two parts differ by $2$ or more.
\end{proof}

The number of orbits was computed by Mesnager and Raja \cite[Theorem 3.2 and Corollary 3.3]{b19}, who counted the ideals
of the poset of bit strings. In the planar model the count becomes transparent, and we give a complete proof.

\begin{theorem}\label{thm:count}
Let $\Dl=\{d_1>\cdots>d_t\}$. The number of $\Aut(\Apl)$-orbits on $\Apl$, equivalently the number of codewords of
$\C_\lambda$, is
$N(\lambda)=(d_t+1)\prod_{i=1}^{t-1}\bigl(d_i-d_{i+1}+1\bigr)=(\lambda_r+1)\prod_{k=2}^{r}\bigl(\lambda_{k-1}-\lambda_k+1\bigr).$
In particular $N=d_1+1$ if $t=1$, and $N=(m+1)(l-m+1)$ if $\Dl=\{l>m\}$.
\end{theorem}

\begin{proof}
The second expression equals the first because a repeated part contributes a factor $\lambda_{k-1}-\lambda_k+1=1$. By
Theorem~\ref{thm:orbits} we count the ideals of $\Pl$, which we identify with $\Pi_D$ by
Proposition~\ref{prop:planar}. We consider the following cases:

\emph{Case 1: coordinates of an ideal.} The diagonal $\Delta_d=\{(s,s+d):1-d\le s\le0\}$ is a chain, ordered by $s$. An
ideal $I$ meets it in an initial segment, so there is a unique integer $a_d\in\{-d,\dots,0\}$ with
$I\cap\Delta_d=\{(s,s+d):1-d\le s\le a_d\}$ (the value $a_d=-d$ meaning $I\cap\Delta_d=\emptyset$). Conversely, every
family $(a_d)_{d\in D}$ with $-d\le a_d\le0$ defines a set $I(a)=\bigcup_d\{(s,s+d):1-d\le s\le a_d\}$ which is
down-closed along each diagonal, and $I\mapsto(a_d)_d$ is injective.

\emph{Case 2: the conditions between two diagonals.} Let $l>m$ be elements of $D$. We claim that $I(a)$ is down-closed
with respect to all relations between $\Delta_l$ and $\Delta_m$ if and only if
\begin{equation}\label{eq:twodiag}
a_l\le a_m\le a_l+(l-m).
\end{equation}
By Proposition~\ref{prop:planar}-(a), for $x=(s,s+l)\in\Delta_l$ and $y=(u,u+m)\in\Delta_m$ we have $y\le x$ if and only if
$u\le s$, and $x\le y$ if and only if $s\le u-(l-m)$.

(A) \emph{Elements of $\Delta_m$ below elements of $I\cap\Delta_l$ lie in $I$ if and only if $a_m\ge a_l$.} If
$a_m\ge a_l$ and $y=(u,u+m)\le x=(s,s+l)$ with $s\le a_l$, then $u\le s\le a_l\le a_m$, so $y\in I$. Conversely suppose
$a_m<a_l$. Then $a_l>a_m\ge-m$, so $a_l\ge1-m$, and $y=(a_l,a_l+m)$ is an element of $\Delta_m$ (as $1-m\le a_l\le0$)
lying below $x=(a_l,a_l+l)\in I$; but $y\notin I$ because $a_l>a_m$.

(B) \emph{Elements of $\Delta_l$ below elements of $I\cap\Delta_m$ lie in $I$ if and only if $a_l\ge a_m-(l-m)$.} If
this holds and $x=(s,s+l)\le y=(u,u+m)$ with $u\le a_m$, then $s\le u-(l-m)\le a_m-(l-m)\le a_l$, so $x\in I$.
Conversely suppose $a_l<a_m-(l-m)$. Then $a_m>a_l+(l-m)\ge-l+(l-m)=-m$, so $y=(a_m,a_m+m)\in I$, and
$s=a_m-(l-m)$ satisfies $1-l\le s\le0$, so $x=(s,s+l)\in\Delta_l$; moreover $x\le y$, but $x\notin I$ because $s>a_l$.

Together, (A) and (B) give inequality~\eqref{eq:twodiag}. Thus, $I(a)$ is an ideal if and only if inequality ~\eqref{eq:twodiag} holds for
every pair $l>m$ in $D$.

\emph{Case 3: consecutive pairs suffice.} Suppose inequality~\eqref{eq:twodiag} holds for each pair $d_i>d_{i+1}$. For $i<j$,
chaining the left inequalities gives $a_{d_i}\le a_{d_{i+1}}\le\cdots\le a_{d_j}$, and chaining the right ones gives
$a_{d_j}\le a_{d_i}+\sum_{k=i}^{j-1}(d_k-d_{k+1})=a_{d_i}+(d_i-d_j)$. So inequality~\eqref{eq:twodiag} holds for $d_i>d_j$.

\emph{Case 4: counting.} Choose $a_{d_t}\in\{-d_t,\dots,0\}$ in $d_t+1$ ways. For $i=t-1,\dots,1$, once $b=a_{d_{i+1}}$
is chosen, inequality~\eqref{eq:twodiag} requires $b-(d_i-d_{i+1})\le a_{d_i}\le b$. All these $d_i-d_{i+1}+1$ values are
admissible, since $b-(d_i-d_{i+1})\ge-d_{i+1}-(d_i-d_{i+1})=-d_i$ and $b\le0$. Multiplying gives the formula. For two
parts $l>m$ it reads $(m+1)(l-m+1)$.
\end{proof}

Counting the same ideals through their antichains of maximal elements gives us a second expression.

\begin{corollary}\label{cor:antichainsum}
With $\Dl=\{d_1>\cdots>d_t\}$,
$ N(\lambda)=1+\sum_{\emptyset\ne S\subseteq\Dl}\min(S)\prod_{k=1}^{|S|-1}\bigl(\sigma_k-\sigma_{k+1}-1\bigr),$
where $S=\{\sigma_1>\sigma_2>\cdots>\sigma_{|S|}\}$; the term indexed by $S$ is the number of antichains of $\Pl$
meeting exactly the diagonals $\Delta_\sigma$, $\sigma\in S$.
\end{corollary}

\begin{proof}
By Theorem~\ref{thm:orbits} we may count antichains of $\Pl$. The empty antichain gives the term $1$. A nonempty
antichain meets a set $S$ of diagonals; write its elements $x_k=(t_k,t_k+\sigma_k)\in\Delta_{\sigma_k}$. By
Proposition~\ref{prop:planar}-(a), $\{x_1,\dots,x_q\}$ is an antichain if and only if $t_k<t_j<t_k+(\sigma_k-\sigma_j)$
for all $k<j$. It suffices to require this for consecutive indices: if $t_k<t_{k+1}<t_k+(\sigma_k-\sigma_{k+1})$ for
each $k$, then for $k<j$ adding up gives $t_k<t_j<t_k+(\sigma_k-\sigma_j)$. Count the choices from the last element
backwards: $t_q$ ranges over $\{1-\sigma_q,\dots,0\}$, giving $\sigma_q=\min(S)$ choices; given $t_{k+1}$, $t_k$ ranges
over $t_{k+1}-(\sigma_k-\sigma_{k+1})+1\le t_k\le t_{k+1}-1$, which gives $\sigma_k-\sigma_{k+1}-1$ choices, and all of
them satisfy the constraint $t_k\ge1-\sigma_k$ because
$t_k\ge t_{k+1}-\sigma_k+\sigma_{k+1}+1\ge(1-\sigma_{k+1})-\sigma_k+\sigma_{k+1}+1=2-\sigma_k$.
\end{proof}

\begin{example}\label{ex:531}
For $\lambda=(5,3,1)$, Theorem~\ref{thm:count} gives $N=(1+1)(3-1+1)(5-3+1)=18$, and Corollary~\ref{cor:antichainsum}
gives $1+(5+3+1)+\bigl(3\cdot1+1\cdot3+1\cdot1\bigr)+1\cdot1\cdot1=18$, as in Figure~\ref{fig:planar}. For
$\lambda=(3,2,1)$ both give $8$. For the partition $\lambda=(7,5,3,3,2,1)$ considered in~\cite{b19},
$\Dl=\{7,5,3,2,1\}$ and $N=2\cdot2\cdot2\cdot3\cdot3=72$.
\end{example}

\subsection{Cover relations}

\begin{theorem}\label{thm:covers}
Let $D=\Dl=\{d_1>\cdots>d_t\}$. Call $d\in D$ \emph{isolated} if $d-1\notin D$ and $d+1\notin D$. Let
$z=(s,h)\in\Delta_d$ and let $d^+$ (resp.\ $d^-$) be the next larger (resp.\ smaller) element of $D$, if it exists. The
elements of $\Pl$ covering $z$ are exactly:
\begin{enumerate}[(i)]
\item $V(z)=(s,s+d^+)$, whenever $d^+$ exists;
\item $H(z)=(s+d-d^-,h)$, whenever $d^-$ exists and $s\le-(d-d^-)$;
\item $\Delta(z)=(s+1,h+1)$, whenever $s\le-1$ and $d$ is isolated.
\end{enumerate}
Consequently, the number of cover relations of $\Pl$ is
$\kappa(\lambda)=2\sum_{i=2}^td_i+\sum_{d\in D\text{ isolated}}(d-1).$
\end{theorem}

\begin{proof}
First, every $w=(s',h')\in\Pl$ with $w>z$ lies above one of the three candidates $V=(s,s+d^+)$, $H=(s+d-d^-,h)$,
$\Delta=(s+1,h+1)$ (when these belong to $\Pl$). Let $w\in\Delta_e$. If $e>d$ then $d^+$ exists, $e\ge d^+$, and
$s'\ge s$, $h'=s'+e\ge s+d^+$, so $w\ge V$; note $V\in\Pl$ since $1-d^+<1-d\le s\le0$. If $e<d$ then $d^-$ exists,
$e\le d^-$, and $h'\ge h$ gives $s'=h'-e\ge h-d^-=s+d-d^-$, so $w\ge H$; moreover $s'\le0$ shows $H\in\Pl$, that is, $s\le-(d-d^-)$. If $e=d$ then $w=(s+j,h+j)$ with $j\ge1$, so $w\ge\Delta$ and $s\le-1$.

Thus the covers of $z$ are the minimal elements among the candidates that belong to $\Pl$. Now $V$ and $H$ are
incomparable: $V$ has the smaller first coordinate ($s<s+d-d^-$) and the larger second coordinate ($s+d^+>s+d=h$).
Further, $V\le\Delta$ if and only if $s+d^+\le h+1$ if and only if $d^+=d+1$; $H\le\Delta$ if and only if $s+d-d^-\le s+1$ if and only if $d^-=d-1$, and in that
case $H\in\Pl$ exactly when $s\le-1$, that is, exactly when $\Delta\in\Pl$; finally $\Delta$ is never below $V$ or $H$ (it
has a larger first coordinate than $V$ and a larger second coordinate than $H$). Therefore $V$ and $H$ are covers
whenever they exist, and $\Delta$ is a cover if and only if it exists and neither $d+1$ nor $d-1$ belongs to $D$. This proves
(i)--(iii).

Counting: each of the $d_i$ points of $\Delta_{d_i}$, $i\ge2$, has a cover of type $V$, giving $\sum_{i\ge2}d_i$. For
$i\le t-1$ the points of $\Delta_{d_i}$ with $1-d_i\le s\le-(d_i-d_{i+1})$ have a cover of type $H$; there are
$d_{i+1}$ of them, giving $\sum_{i\ge2}d_i$ again. Each isolated $d$ contributes the $d-1$ points of $\Delta_d$ with
$s\le-1$.
\end{proof}

\begin{corollary}\label{cor:twoparts}
If $\Dl=\{l>m\}$, then $\kappa(\lambda)=2m$ when $l=m+1$ (and $\Pl$ is a chain), and $\kappa(\lambda)=l+3m-2$ when
$l\ge m+2$. If $l=m+2$, then $\Pl$ is the ordinal sum $\mathbf{1}\oplus\mathbf{A}_2\oplus\cdots\oplus\mathbf{A}_2\oplus\mathbf{1}$
of a point, $m$ copies of the two-element antichain $\mathbf{A}_2$, and a point; thus $e(\Pl)=2^m$ and $N(\lambda)=3m+3$.
\end{corollary}

\begin{proof}
The formula for $\kappa$ is Theorem~\ref{thm:covers}: for $l=m+1$ no part is isolated, and for $l\ge m+2$ both are
isolated. Let $l=m+2$, write $x_a=(a,a+l)$, $1-l\le a\le0$, and $y_c=(c,c+m)$, $1-m\le c\le0$. By
Proposition~\ref{prop:planar}-(a), $y_c\le x_a$ if and only if $c\le a$, and $x_a\le y_c$ if and only if $c\ge a+2$; so $y_c$ is incomparable
exactly with $x_{c-1}$. The blocks $B_c=\{x_{c-1},y_c\}$, $1-m\le c\le0$, are antichains, every element of $B_c$ is
below every element of $B_{c+1}$ (check: $x_{c-1}<x_c$, $x_{c-1}<y_{c+1}$, $y_c<x_c$, $y_c<y_{c+1}$), and the remaining
elements $x_{-m-1}=\hat m$ and $x_0=\hat M$ are the minimum and the maximum. A linear extension of an ordinal sum is a
concatenation of linear extensions of the summands, so $e=2^m$, and the ideals are $\emptyset$ and $\{\hat m\}$. Thus for each block, the ideals consisting of $\hat m$, all lower blocks, and either one or both elements of that block; and finally $\Pl$ itself. Therefore $N(\lambda)=1+1+3m+1=3m+3$.
\end{proof}

\section{Order polytopes as code polytopes}\label{sec:orderpoly}

In this section $P$ is an arbitrary finite poset with $n$ elements, and we study the binary code
$\C(P)=\{\boldsymbol{\chi}_I:I\in J(P)\}\subseteq\{0,1\}^P$
of characteristic vectors of its order ideals, which we call the \emph{ideal code} of $P$. It is non-linear in general
(it contains $\mathbf{0}$ and $\mathbf{1}$, and is closed under coordinatewise min and max, that is, under intersection
and union of supports, but not under addition). Its code polytope is Stanley's order polytope~\cite{b28}; we use the
convention of ideals (Stanley uses filters, which amounts to replacing $x$ by $\mathbf{1}-x$). The results of
Subsections 7.1--7.3 on vertices, facets, edges, volume and Ehrhart polynomial are known, due to Stanley~\cite{b28} and
Hibi--Li~\cite{b14}; we state them in the language of codes and indicate the proofs briefly, referring to the original
papers for details. Corollary~\ref{cor:cubeonly}, Proposition~\ref{prop:minmax} and Remark~\ref{rem:principal} are our new
observations.

\begin{definition}\label{def:orderpoly}
The \emph{order polytope} of $P$ is
$\cO(P)=\{x\in\R^P:\ 0\le x_a\le1\text{ for all }a,\ \ x_a\ge x_b\text{ whenever }a\le b\}.$
\end{definition}

In the subsequent results, we determine the vertices, dimensions, facets and edges of the order polytope $\cO(P)$.

\begin{theorem}\label{thm:vertices}
$\cO(P)=\conv\C(P)$, and the vertices of $\cO(P)$ are exactly the vectors $\boldsymbol{\chi}_I$, $I\in J(P)$.
\end{theorem}

\begin{proof}[Proof]
Each $\boldsymbol{\chi}_I$ satisfies the defining inequalities, since $b\in I$ and $a\le b$ imply $a\in I$. Conversely,
if $x\in\cO(P)$ takes the distinct positive values $1\ge\tau_1>\cdots>\tau_q>0$, its level sets
$I_j=\{a:x_a\ge\tau_j\}$ are ideals with $I_1\subseteq\cdots\subseteq I_q$, and with $\tau_{q+1}=0$,
\begin{equation}\label{eq:levelsets}
x=(1-\tau_1)\boldsymbol{\chi}_\emptyset+\sum_{j=1}^q(\tau_j-\tau_{j+1})\boldsymbol{\chi}_{I_j},
\end{equation}
a convex combination (evaluate both sides at $a$ with $x_a=\tau_k$). The vertex statement follows from
Lemma~\ref{lem:faces}-(a),(d). See~\cite{b28}.
\end{proof}

\begin{theorem}\label{thm:facets}
$\cO(P)$ is full dimensional, $\dim\cO(P)=n$, and its facets are given by the following inequalities:
\begin{enumerate}
\item[(F1)] $x_a\ge x_b$ for each cover relation $a\lessdot b$ of $P$;
\item[(F2)] $x_a\le1$ for each minimal element $a$ of $P$;
\item[(F3)] $x_b\ge0$ for each maximal element $b$ of $P$.
\end{enumerate}
In particular the number of facets equals the number of cover relations of $\hat P$, namely the number of covers of $P$
plus the numbers of minimal and of maximal elements of $P$.
\end{theorem}

\begin{proof}[Proof]
A linear extension $\sigma$ gives the $n+1$ affinely independent vertices $\boldsymbol{\chi}_{\{\sigma(1),\dots,\sigma(k)\}}$,
so $\dim\cO(P)=n$. The inequalities (F1)--(F3) imply all defining inequalities by transitivity along saturated chains.
The face of (F2) at a minimal $a$ is $\{1\}\times\cO(P\setminus\{a\})$, that of (F3) at a maximal $b$ is
$\{0\}\times\cO(P\setminus\{b\})$, and that of (F1) at a cover $a\lessdot b$ is affinely isomorphic to $\cO(Q)$, where
$Q$ is obtained from $P$ by identifying $a$ and $b$; all three have dimension $n-1$. Distinct inequalities in the list
are not positive multiples of each other, so they define distinct facets. See~\cite{b28} for details.
\end{proof}

\begin{theorem}\label{thm:hibiliedges}
Let $I\ne J$ be ideals of $P$. Then $[\boldsymbol{\chi}_I,\boldsymbol{\chi}_J]$ is an edge of $\cO(P)$ if and only if
$I\subsetneq J$ or $J\subsetneq I$, and the difference $(J\setminus I$, resp.\ $I\setminus J)$ is connected.
\end{theorem}

\begin{proof}[Proof]
If $I,J$ are incomparable, then
$\frac12(\boldsymbol{\chi}_I+\boldsymbol{\chi}_J)=\frac12(\boldsymbol{\chi}_{I\cap J}+\boldsymbol{\chi}_{I\cup J})$; if
$I\subsetneq J$ and $J\setminus I=D_1\sqcup D_2$ with no comparabilities between the nonempty parts $D_1,D_2$, then
$I\cup D_1$ and $I\cup D_2$ are ideals and
$\frac12(\boldsymbol{\chi}_I+\boldsymbol{\chi}_J)=\frac12(\boldsymbol{\chi}_{I\cup D_1}+\boldsymbol{\chi}_{I\cup D_2})$.
In both cases $[\boldsymbol{\chi}_I,\boldsymbol{\chi}_J]$ is not an edge by Lemma~\ref{lem:faces}-(e). Conversely, if
$I\subsetneq J$ and $D=J\setminus I$ is connected, the face of $\cO(P)$ on which $x_c=1$ $(c\in I)$, $x_c=0$
$(c\notin J)$ and $x_c=x_d$ for every cover $c\lessdot d$ of the induced subposet $D$ contains no vertex other than
$\boldsymbol{\chi}_I$ and $\boldsymbol{\chi}_J$, because the Hasse diagram of $D$ is connected. See~\cite{b14} for
details.
\end{proof}

\begin{corollary}\label{cor:cubeonly}
The graph of $\cO(P)$ contains the Hasse diagram of the distributive lattice $J(P)$, and every edge joins two comparable
ideals. The two graphs coincide if and only if $P$ is an antichain, that is, if and only if $\C(P)=\{0,1\}^n$ and
$\cO(P)$ is the cube.
\end{corollary}

\begin{proof}
A cover $I\lessdot J$ in $J(P)$ has $|J\setminus I|=1$, a connected set, so it is an edge; comparability follows from
Theorem~\ref{thm:hibiliedges}. If $P$ is an antichain, a subset is connected only if it is a singleton, so the edges are
exactly the covers. If $P$ is not an antichain choose a cover $a\lessdot b$ and put $J={\downarrow}b$,
$I=J\setminus\{a,b\}$. Then $I$ is an ideal: if $y\le x\in I$ then $y\in J$, $y\ne b$ (otherwise $b\le x<b$) and
$y\ne a$ (otherwise $a<x<b$, contradicting $a\lessdot b$). Since $J\setminus I=\{a,b\}$ is connected,
$[\boldsymbol{\chi}_I,\boldsymbol{\chi}_J]$ is an edge which is not a cover in $J(P)$.
\end{proof}

Corollary~\ref{cor:cubeonly} and Theorem~\ref{thm:cover} together give the precise relation between cover relations of a
code and edges of its polytope, for the class of ideal codes: every cover of the support order is an edge, all edges
join comparable codewords, and the edges are exactly the covers only for the full cube.

\begin{figure}[ht]
\centering
\begin{tikzpicture}[scale=0.85,
  nd/.style={circle,draw=blue!50,fill=blue!5,thick,minimum size=8mm,inner sep=0pt,font=\scriptsize\ttfamily}]
  \begin{scope}
  \node[nd] (a0) at (0,0) {000};
  \node[nd] (a1) at (-1.4,1.6) {100};
  \node[nd] (a2) at (1.4,1.6) {010};
  \node[nd] (a3) at (0,3.2) {110};
  \node[nd] (a4) at (0,4.8) {111};
  \draw[thick] (a0)--(a1) (a0)--(a2) (a1)--(a3) (a2)--(a3) (a3)--(a4);
  \draw[red,dashed,thick] (a1)--(a4) (a2)--(a4);
  \draw[red,dashed,thick] (a0) .. controls (3.4,0.5) and (3.4,4.3) .. (a4);
  \node at (0,-0.9) {\small V-poset: square pyramid};
  \end{scope}
  \begin{scope}[xshift=6cm]
  \node[nd] (b0) at (0,0) {000};
  \node[nd] (b1) at (-1.6,1.6) {100};
  \node[nd] (b2) at (0,1.6) {010};
  \node[nd] (b3) at (1.6,1.6) {001};
  \node[nd] (b4) at (-1.6,3.2) {110};
  \node[nd] (b5) at (0,3.2) {101};
  \node[nd] (b6) at (1.6,3.2) {011};
  \node[nd] (b7) at (0,4.8) {111};
  \draw[thick] (b0)--(b1) (b0)--(b2) (b0)--(b3)
    (b1)--(b4) (b1)--(b5) (b2)--(b4) (b2)--(b6) (b3)--(b5) (b3)--(b6)
    (b4)--(b7) (b5)--(b7) (b6)--(b7);
  \node at (0,-0.9) {\small antichain: the cube};
  \end{scope}
\end{tikzpicture}
\caption{Left: the ideal code of the V-poset; black lines form the Hasse diagram of $J(P)$, red dashed lines are the
additional edges of $\cO(P)$. Right: for an antichain the Hasse diagram of $J(P)$ is the whole graph of the cube.}
\label{fig:pyramid}
\end{figure}
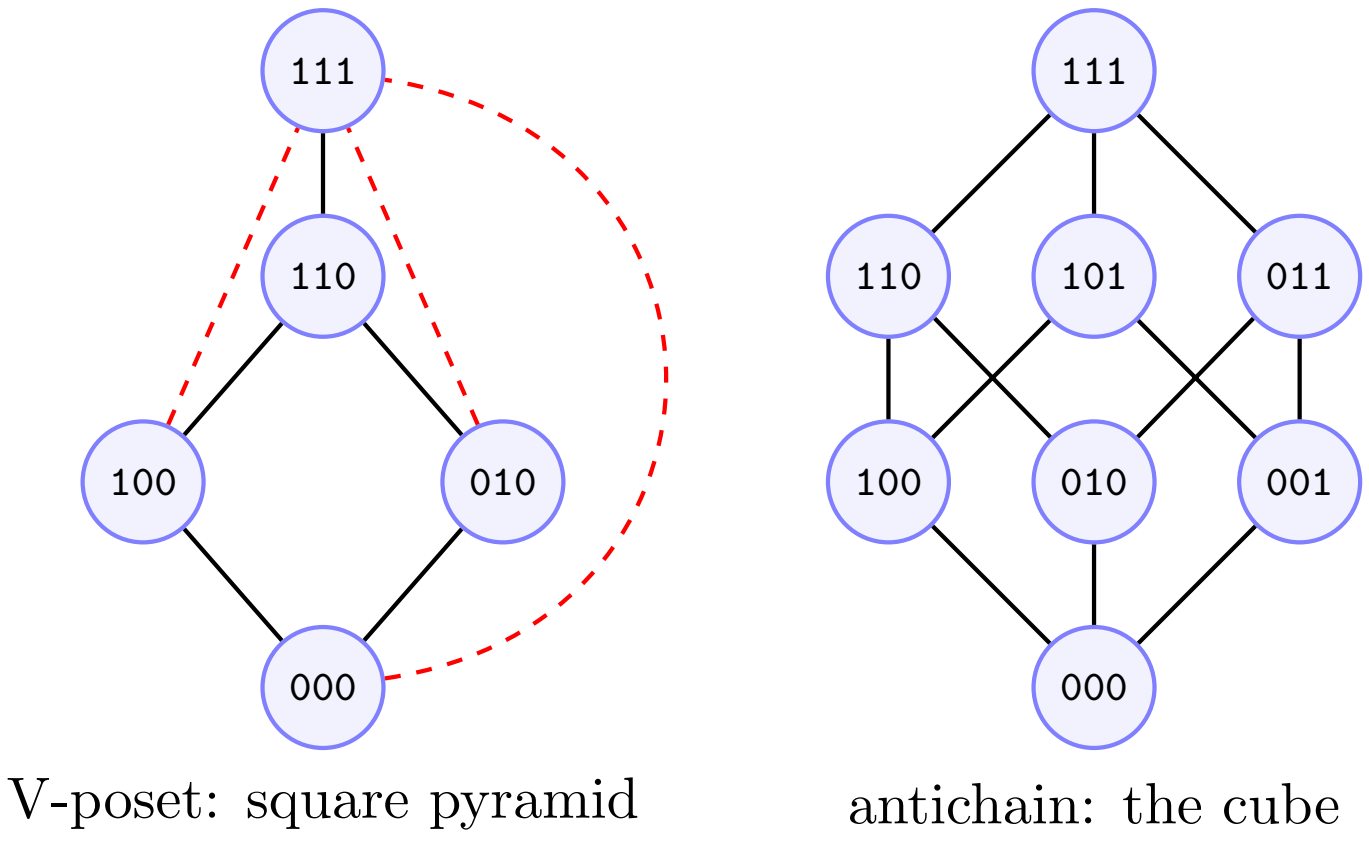

\begin{example}\label{ex:Vposet}
Let $P=\{x_1,x_2,x_3\}$ with $x_1<x_3$ and $x_2<x_3$ (the ``V'' poset). Its ideals are
$\emptyset,\{x_1\},\{x_2\},\{x_1,x_2\},P$, so $\C(P)=\{000,100,010,110,111\}$ and $\cO(P)$ is a square pyramid with
apex $111$ (Figure~\ref{fig:pyramid}). Its facets are $x_1\ge x_3$, $x_2\ge x_3$ (covers), $x_1\le1$, $x_2\le1$
(minimal elements) and $x_3\ge0$ (maximal element): five facets, as predicted by Theorem~\ref{thm:facets}. The Hasse
diagram of $J(P)$ has five edges, while the pyramid has eight: the extra edges $[000,111]$, $[100,111]$ and $[010,111]$
correspond to the connected differences $P$, $\{x_2,x_3\}$ and $\{x_1,x_3\}$. By contrast, if $P$ is an antichain of
size $3$ then $\C(P)=\F_2^3$, and the Hasse diagram of $J(P)$ and the graph of $\cO(P)$ are both the $3$-cube
(Figure~\ref{fig:pyramid}, right). The square pyramid is one of the four $3$-polytopes which, by Kashyap's
classification \cite[Theorem 4.11]{b15}, can occur as $3$-dimensional faces of code polytopes of binary linear codes;
here it arises as the whole code polytope of a non-linear ideal code.
\end{example}

\begin{remark}\label{rem:principal}
One may also attach to $P$ the linear code spanned over $\F_2$ by the characteristic vectors of the principal
ideals ${\downarrow}x$, $x\in P$. This code is always the whole space $\F_2^n$: ordering $P$ by a linear extension, the
matrix with rows $\boldsymbol{\chi}_{{\downarrow}x}$ is lower unitriangular (row $x$ has a $1$ in column $x$ and zeros in
columns after $x$), therefore, invertible over $\F_2$. So the linear span loses all information about $P$, and it is the
non-linear code $\C(P)$ that carries the poset structure. Poset structure can also be encoded in the metric instead of
the code, as in the poset metrics of Brualdi, Graves and Lawrence~\cite{b6}, where
$\operatorname{wt}_P(\mathbf{c})=|{\downarrow}\supp\mathbf{c}|$; on $\C(P)$ this weight coincides with the Hamming
weight.
\end{remark}

\subsection{Diameter, volume and Ehrhart polynomial}

\begin{proposition}\label{prop:minmax}
Suppose $P$ is nonempty and has a unique minimal element and a unique maximal element. Then $\boldsymbol{\chi}_\emptyset$
and $\boldsymbol{\chi}_P$ are adjacent to every other vertex of $\cO(P)$, so the graph of $\cO(P)$ has diameter at most
$2$. The diameter is $1$ if and only if $P$ is a chain, in which case $\cO(P)$ is an $n$-simplex.
\end{proposition}

\begin{proof}
A nonempty ideal $I$ contains the minimum $\hat m$, which is comparable with every element, so $I=I\setminus\emptyset$ is
connected and $[\boldsymbol{\chi}_\emptyset,\boldsymbol{\chi}_I]$ is an edge. A proper ideal $I$ has $P\setminus I$ a
nonempty filter containing the maximum, so $P\setminus I$ is connected and $[\boldsymbol{\chi}_I,\boldsymbol{\chi}_P]$
is an edge. Therefore any two vertices are joined by a path of length at most two through $\boldsymbol{\chi}_\emptyset$. If
$P$ is a chain, its $n+1$ ideals are pairwise comparable with differences that are intervals of the chain, thus
connected; so the graph is complete, and $\cO(P)$, having $n+1$ affinely independent vertices, is a simplex. If
$a\parallel b$ in $P$, then ${\downarrow}a$ and ${\downarrow}b$ are incomparable ideals, not adjacent by
Theorem~\ref{thm:hibiliedges}.
\end{proof}

\begin{theorem}\label{thm:triang}
The simplices $\Delta_\sigma=\{x:1\ge x_{\sigma(1)}\ge x_{\sigma(2)}\ge\cdots\ge x_{\sigma(n)}\ge0\}$, where $\sigma$
runs over the linear extensions of $P$, triangulate $\cO(P)$. Consequently $\vol\cO(P)=e(P)/n!$.
\end{theorem}

\begin{proof}[Proof]
Each $\Delta_\sigma$ lies in $\cO(P)$, and every $x\in\cO(P)$ lies in $\Delta_\sigma$ for the linear extension $\sigma$
that lists $P$ by decreasing values of $x$, ties broken by a fixed linear extension. Interiors of distinct
$\Delta_\sigma$ are disjoint, since an interior point has distinct coordinates whose decreasing order is $\sigma$, and
each $\Delta_\sigma$ is a coordinate permutation of $\{1\ge y_1\ge\cdots\ge y_n\ge0\}$, of volume $1/n!$.
See~\cite{b28}.
\end{proof}

\begin{theorem}\label{thm:ehrhart}
For an integer $k\ge0$, the lattice points of the dilate $k\cO(P)$ are in bijection with multichains
$I_1\supseteq I_2\supseteq\cdots\supseteq I_k$ in $J(P)$. Their number $L_P(k)$ is a polynomial in $k$ of degree $n$
with leading coefficient $e(P)/n!$, $L_P(0)=1$, $L_P(1)=|J(P)|$, and $L_P(k)=\Omega(P,k+1)$, the number of order
preserving maps from $P$ to a chain with $k+1$ elements.
\end{theorem}

\begin{proof}[Proof]
A lattice point of $k\cO(P)$ is an order-reversing map $f:P\to\{0,1,\dots,k\}$, and
$f=\sum_{j=1}^k\boldsymbol{\chi}_{I_j}$ with $I_j=\{a:f(a)\ge j\}$ gives the bijection with multichains. Grouping the
maps $f$ according to their image, one obtains $L_P(k)=\sum_{j=1}^nw_j\binom{k+1}{j}$, where $w_j$ is the number of
surjective order-reversing maps onto $\{1,\dots,j\}$, and $w_n=e(P)$; this is a polynomial of degree $n$ with leading
coefficient $e(P)/n!$. This is Stanley's order polynomial; see~\cite{b28} and \cite[Chapter 3]{b29}.
\end{proof}

\section{The polytope of an automorphism orbit code}\label{sec:orbitpoly}

In this section we combine the description of orbits by order ideals (Section~\ref{sec:orbits}), the planar model of
$\Pl$ (Section~\ref{sec:planar}) and the general theory of order polytopes (Section~\ref{sec:orderpoly}) to describe the
code polytope of an automorphism orbit code completely: its dimension, vertices, facets, edges, diameter, volume and
Ehrhart polynomial, each expressed in terms of the partition $\lambda$ and interpreted in terms of orbits. We close the
section with explicit examples and tables. Recall that $\Dl=\{d_1>\cdots>d_t\}$, $n_\lambda=\sum_id_i$, that
$\kappa(\lambda)$ is given by Theorem~\ref{thm:covers}, $N(\lambda)$ by Theorem~\ref{thm:count} and $\omega(D)$ by
Theorem~\ref{thm:width}.

\begin{theorem}\label{thm:main8}
Let $\lambda$ be a partition, $p$ a prime, and $\C_\lambda$ the orbit code of $\Apl$. Then the following statements hold:
\begin{enumerate}[(a)]
\item $\conv(\C_\lambda)=\cO(\Pl)$. It is full dimensional in $\R^{n_\lambda}$; its vertices are the codewords of the
$N(\lambda)$ orbits of $\Aut(\Apl)$, and it does not depend on $p$ or on the multiplicities of the parts of $\lambda$.
\item Its facets are the $\kappa(\lambda)+2$ inequalities
$x_z\ge x_w \ (z\lessdot w\text{ in }\Pl),\ x_{(\lambda_1-1,\lambda_1)}\le1,\ x_{(0,\lambda_1)}\ge0,$
where the covers are listed in Theorem~\ref{thm:covers}.
\item Two orbits $\cO\ne\cO'$ are adjacent if and only if one is a degeneration of the other, say
$\cO'\subseteq\operatorname{End}(\Apl)\cdot\cO$, and $I(\cO)\setminus I(\cO')$ is connected. The zero orbit and the orbit
of $e_1$ are adjacent to all other orbits, and the graph of $\conv(\C_\lambda)$ has diameter at most $2$.
\item The following are equivalent: $\conv(\C_\lambda)$ is a simplex; its graph is complete; the orbits are totally
ordered by degeneration; $\Pl$ is a chain; $\Dl\subseteq\{\lambda_1,\lambda_1-1\}$. In this case
$N(\lambda)=n_\lambda+1$.
\item $\vol(\conv(\C_\lambda))=e(\Pl)/n_\lambda!$, and $e(\Pl)$ is the number of maximal chains
$\{0\}=\cO_0,\cO_1,\dots,\cO_{n_\lambda}$ of orbits in which each orbit is a degeneration of the next and consecutive
ideals differ by one element.
\item For $k\ge0$ the number of lattice points of $k\conv(\C_\lambda)$ equals the number of sequences of fully invariant
subgroups $A_{I_1}\supseteq A_{I_2}\supseteq\cdots\supseteq A_{I_k}$ of the form of Theorem~\ref{thm:orbits}-(e),
equivalently of sequences of orbits $\cO_1,\dots,\cO_k$ each of which is a degeneration of the previous one.
\end{enumerate}
\end{theorem}

\begin{proof}
(a) By Definition~\ref{def:orbitcode} and Theorem~\ref{thm:orbits}, $\C_\lambda=\C(\Pl)$, and
Theorem~\ref{thm:vertices} gives $\conv\C(\Pl)=\cO(\Pl)$. Full dimensionality is in Theorem~\ref{thm:facets}; $\Pl$
depends only on $\Dl$.

(b) Theorem~\ref{thm:facets} together with Proposition~\ref{prop:planar}-(b) (one minimal and one
maximal element) and Theorem~\ref{thm:covers}.

(c) Theorem~\ref{thm:hibiliedges} and Theorem~\ref{thm:orbits}-(d) for the first statement. The orbit of $e_1$ (the canonical element $a_{\Pl}=e_{(\lambda_1)}$, up to permutation of equal
summands) corresponds to the ideal $\Pl$; the zero orbit to $\emptyset$. Proposition~\ref{prop:minmax} applies by
Proposition~\ref{prop:planar}-(b).

(d) Proposition~\ref{prop:minmax}, Theorem~\ref{thm:orbits}-(d) and Theorem~\ref{thm:width}; a chain with $n$ elements has $n+1$ ideals.

(e) Theorem~\ref{thm:triang} and the bijection
between linear extensions and maximal chains of $J(P)$.

(f) Theorem~\ref{thm:ehrhart} and
Theorem~\ref{thm:orbits}-(d),(e).
\end{proof}

\begin{corollary}\label{cor:twopartspoly}
Let $\Dl=\{l>m\}$ with $l\ge m+2$. Then $\conv(\C_\lambda)$ has dimension $l+m$, $(m+1)(l-m+1)$ vertices and $l+3m$
facets. If $l=m+2$ its normalised volume $(2m+2)!\vol$ is $2^m$.
\end{corollary}

\begin{proof}
Follows from Theorem~\ref{thm:main8}, Theorem~\ref{thm:count} and Corollary~\ref{cor:twoparts}.
\end{proof}

A polytope of dimension $n$ is \emph{simple} if each vertex lies on exactly $n$ edges. For binary linear codes,
Kashyap \cite[Lemmas 5.3 and 5.4]{b15} showed that the code polytope is simple if and only if the code is a direct sum
of simplex codes, and is a simplex if and only if the code is a simplex code. For automorphism orbit codes the two
properties coincide.

\begin{corollary}\label{cor:simple}
The code polytope $\conv(\C_\lambda)$ is simple if and only if it is a simplex, that is, if and only if
$\Dl\subseteq\{\lambda_1,\lambda_1-1\}$.
\end{corollary}

\begin{proof}
A simplex of dimension $n$ is simple, since each of its $n+1$ vertices is joined by an edge to each of the other $n$.
Conversely suppose $\conv(\C_\lambda)$ is simple; it has dimension $n=n_\lambda$ by Theorem~\ref{thm:main8}-(a). By
Theorem~\ref{thm:main8}-(c), the vertex $\boldsymbol{\chi}_\emptyset$ (the zero orbit) is adjacent to all other
$N(\lambda)-1$ vertices, so $N(\lambda)-1=n$. A full dimensional polytope in $\R^n$ with $n+1$ vertices is a simplex,
since its vertices must be affinely independent. The last equivalence is Theorem~\ref{thm:main8}-(d).
\end{proof}

\begin{example}\label{ex:cyclicpoly}
For $\lambda=(k)$, or more generally $\lambda=(k,k,\dots,k)$, the orbit polytope is the $k$-simplex with vertices
$\mathbf{0},\varepsilon_1,\varepsilon_1+\varepsilon_2,\dots,\mathbf{1}$ (staircase vectors). For $\Z/8\Z$ this is the
tetrahedron with vertices $000,100,110,111$ of Example~\ref{ex:cyclic}. Note the contrast with Example~\ref{ex:z8}: the
digit vectors of the orbit of $5$ form the square face $\{x_1=1\}$ of the cube, whereas the orbit code assigns one
vertex to the whole orbit.
\end{example}

\begin{example}Let $\lambda=(3,1)$.\label{ex:31poly} Order the coordinates as $\bigl((2,3),(1,3),(0,1),(0,3)\bigr)$. The six codewords (Table~\ref{tab:31}) are
$0000,\ 1000,\ 1100,\ 1010,\ 1110,\ 1111.$
The polytope is $4$-dimensional with $6$ vertices and $6$ facets: $x_1\le1$, $x_1\ge x_2$, $x_1\ge x_3$, $x_2\ge x_4$,
$x_3\ge x_4$, $x_4\ge0$. By Theorem~\ref{thm:hibiliedges} its $13$ edges are all pairs of comparable ideals except the
pair $\{(2,3)\}\subset\{(2,3),(1,3),(0,1)\}$, whose difference $\{(1,3),(0,1)\}$ is an antichain: there are $14$
comparable pairs, and exactly one is not an edge. The two linear extensions give $\vol=2/4!=1/12$, and the Ehrhart
polynomial is
$ L(k)=\frac{(k+1)(k+2)^2(k+3)}{12}=1,\ 6,\ 20,\ 50,\ 105,\dots $
\end{example}

Table~\ref{tab:invariants} collects the main invariants for small $\Dl$, and Table~\ref{tab:ehrhart} some Ehrhart
polynomials. The numbers of vertices and facets are given by Theorems~\ref{thm:count} and~\ref{thm:covers}, the edges
are counted with the criterion of Theorem~\ref{thm:hibiliedges}, the volumes are $e(\Pl)/n_\lambda!$ by
Theorem~\ref{thm:triang}, and the Ehrhart polynomials are obtained from Theorem~\ref{thm:ehrhart} by counting
multichains of ideals.

\begin{table}[ht]
\centering
\begin{tabular}{lcccccc}
\toprule
$\Dl$ & $n_\lambda$ & vertices $N(\lambda)$ & facets $\kappa+2$ & edges & $e(\Pl)$ & width $\omega$\\
\midrule
$\{3\}$ & 3 & 4 & 4 & 6 & 1 & 1\\
$\{2,1\}$ & 3 & 4 & 4 & 6 & 1 & 1\\
$\{3,1\}$ & 4 & 6 & 6 & 13 & 2 & 2\\
$\{3,2\}$ & 5 & 6 & 6 & 15 & 1 & 1\\
$\{4,1\}$ & 5 & 8 & 7 & 22 & 3 & 2\\
$\{4,2\}$ & 6 & 9 & 10 & 32 & 4 & 2\\
$\{3,2,1\}$ & 6 & 8 & 8 & 26 & 2 & 2\\
$\{4,3\}$ & 7 & 8 & 8 & 28 & 1 & 1\\
$\{5,2\}$ & 7 & 12 & 11 & 52 & 8 & 2\\
$\{4,2,1\}$ & 7 & 12 & 11 & 52 & 8 & 2\\
$\{5,3,1\}$ & 9 & 18 & 16 & 111 & 32 & 3\\
\bottomrule
\end{tabular}
\caption{Invariants of the orbit code polytope $\conv(\C_\lambda)=\cO(\Pl)$.}\label{tab:invariants}
\end{table}

\begin{table}[ht]
\centering
\begin{tabular}{ll}
\toprule
$\Dl$ & Ehrhart polynomial $L(k)$\\
\midrule
$\{3\}$, $\{2,1\}$ & $\frac16(k+1)(k+2)(k+3)$\\
$\{3,1\}$ & $\frac1{12}(k+1)(k+2)^2(k+3)$\\
$\{4,1\}$ & $\frac1{120}(k+1)(k+2)(k+3)(k+4)(3k+5)$\\
$\{4,2\}$ & $\frac1{360}(k+1)(k+2)(k+3)(k+4)(2k^2+10k+15)$\\
$\{3,2,1\}$ & $\frac1{360}(k+1)(k+2)(k+3)^2(k+4)(k+5)$\\
$\{5,2\}$ & $\frac1{2520}(k+1)(k+2)(k+3)(k+4)(k+5)(4k^2+17k+21)$\\
$\{5,3\}$ & $\frac1{5040}(k+1)(k+2)(k+3)^2(k+4)(k+5)(k^2+6k+14)$\\
\bottomrule
\end{tabular}
\caption{Ehrhart polynomials of orbit code polytopes; $L(1)$ is the number of orbits.}\label{tab:ehrhart}
\end{table}

\begin{remark}\label{rem:reciprocity}
Each polynomial in Table~\ref{tab:ehrhart} is divisible by $(k+1)(k+2)\cdots(k+c)$, where $c$ is the size of a longest
chain of $\Pl$ ($c=3,3,4,4,5,5,5$ in the rows of the table). This is a general consequence of Ehrhart
reciprocity~\cite{b3}: $L_P(-j)=(-1)^nL_P^\circ(j)$, where $L_P^\circ(j)$ counts lattice points in the interior of
$j\cO(P)$. Since $\cO(P)$ is full dimensional, its interior is obtained by making the facet inequalities strict, and a
lattice point of the interior of $j\cO(P)$ is a map $f:P\to\{1,\dots,j-1\}$ with $f(a)>f(b)$ whenever $a<b$. Such a map
exists if and only if $j-1\ge c$; thus $L_P(-j)=0$ for $1\le j\le c$. Observe also that $(4,2,1)$ and $(5,2)$ share
all invariants in Table~\ref{tab:invariants}: a direct check shows $P_{(4,2,1)}\cong P_{(5,2)}$, so non-isomorphic
groups with different sets of distinct parts can have affinely isomorphic orbit polytopes (another instance is $\{3\}$
and $\{2,1\}$, both giving a chain with three elements). See Problem~\ref{prob:iso}.
\end{remark}

\section{Canonical representatives and the chain polytope}\label{sec:chain}

By Theorem~\ref{thm:orbits}, every orbit has the canonical representative $a_I$, whose nonzero coordinates sit at the
positions of the antichain $\max(I)$. The representative code $\mathcal{R}_\lambda=\{\boldsymbol{\chi}_{\max(I)}:I\in
J(\Pl)\}$ of Definition~\ref{def:orbitcode} records these supports; it has the same number of codewords as
$\C_\lambda$, and its codewords have weight at most $\omega(\Dl)$ by Theorem~\ref{thm:width}. Its code polytope is the
second poset polytope of Stanley~\cite{b28}. In this section we recall Stanley's results on this polytope with brief
proofs (Subsections 9.1 and 9.2), and then give a new and self-contained proof of the criterion of Hibi and
Li~\cite{b13} for the equivalence of the two polytopes, based on an exact formula for the difference of their numbers
of facets (Lemma~\ref{lem:facetdiff}) and an explicit unimodular map (Theorem~\ref{thm:hibili}). These, and
Theorem~\ref{thm:unimod}, are proved in full. Throughout, $P$ is a finite poset with $n$ elements. A chain $c_1\lessdot c_2\lessdot\cdots\lessdot c_k$ in which each
element covers the previous one is called \emph{saturated}. For $a\in P$ let $\operatorname{up}(a)$ be the set of upper
covers of $a$ in $P$.

\begin{definition}[\cite{b28}]\label{def:chainpoly}
The \emph{chain polytope} of $P$ is
$\mathcal{Q}(P)=\Bigl\{y\in\R^P:\ y_a\ge0\text{ for all }a,\ \ \sum_{a\in K}y_a\le1\text{ for every chain }K\subseteq P\Bigr\}.$
\end{definition}

\subsection{The transfer map}

Define $\Phi,\Psi:\R^P\to\R^P$ by
$\Phi(x)_a=x_a-\max\{x_b:b\in\operatorname{up}(a)\},\Psi(y)_a=\max\Bigl\{\sum_{i=1}^ky_{c_i}:\ a=c_1\lessdot c_2\lessdot\cdots\lessdot c_k\text{ saturated}\Bigr\},$
with the convention $\max\emptyset=0$ in the first formula (the second maximum always contains the one-element chain
$(a)$). Equivalently, $\Psi(y)$ is the unique vector satisfying the recursion
\begin{equation}\label{eq:psirec}
\Psi(y)_a=y_a+\max\{\Psi(y)_b:b\in\operatorname{up}(a)\},
\end{equation}
because a saturated chain starting at $a$ is either $(a)$ or $a$ followed by a saturated chain starting at an upper
cover of $a$.

\begin{theorem}\label{thm:transfer} Let $\Phi,\Psi:\R^P\to\R^P$ be transfer maps defined as before. Then the following statements hold.
\begin{enumerate}[(a)]
\item $\Phi$ maps $\cO(P)$ bijectively onto $\mathcal{Q}(P)$, with inverse $\Psi$. Both maps are positively homogeneous,
so for every integer $k\ge0$ they restrict to mutually inverse bijections between the lattice points of $k\cO(P)$ and of
$k\mathcal{Q}(P)$.
\item $\Phi(\boldsymbol{\chi}_I)=\boldsymbol{\chi}_{\max(I)}$ for every ideal $I$, and for every chain of ideals
$I_1\subseteq\cdots\subseteq I_q$ and $\alpha_j\ge0$ one has
$\Phi\bigl(\sum_j\alpha_j\boldsymbol{\chi}_{I_j}\bigr)=\sum_j\alpha_j\boldsymbol{\chi}_{\max(I_j)}$.
\item $\mathcal{Q}(P)=\conv\{\boldsymbol{\chi}_A:A\text{ an antichain of }P\}$, and these vectors are exactly its
vertices. Thus $\conv(\mathcal{R}_\lambda)=\mathcal{Q}(\Pl)$.
\item $\cO(P)$ and $\mathcal{Q}(P)$ have the same Ehrhart polynomial, therefore, the same volume $e(P)/n!$.
\end{enumerate}
\end{theorem}

\begin{proof}[Proof]
(a) For $x\in\cO(P)$ one has $\Phi(x)\ge0$, and along a chain $c_1<\cdots<c_k$ the inequalities
$\Phi(x)_{c_i}\le x_{c_i}-x_{c_{i+1}}$ telescope to $\sum_i\Phi(x)_{c_i}\le x_{c_1}\le1$; so $\Phi(x)\in\mathcal{Q}(P)$.
For $y\in\mathcal{Q}(P)$, $\Psi(y)$ is order-reversing with values in $[0,1]$. The recursion~\eqref{eq:psirec} gives
$\Phi\circ\Psi=\mathrm{id}$, and downward induction on $P$ gives $\Psi\circ\Phi=\mathrm{id}$. Both maps are positively
homogeneous and preserve integrality. See~\cite{b28}.

(b) If $a\notin I$, no upper cover of $a$ lies in $I$, so $\Phi(\boldsymbol{\chi}_I)_a=0$; if $a\in I$, then
$\Phi(\boldsymbol{\chi}_I)_a=1$ exactly when no upper cover of $a$ lies in $I$, that is, when $a\in\max(I)$. For a chain of
ideals, some upper cover of $a$ lies in every $I_j$ that contains any upper cover of $a$, so the maxima in $\Phi$ are
attained simultaneously and $\Phi$ is additive on such combinations.

(c) Write $\Psi(y)$ as in~\eqref{eq:levelsets} and apply (a) and (b): $y$ is a convex combination of antichain vectors,
which lie in $\mathcal{Q}(P)$ and are vertices by Lemma~\ref{lem:faces}-(d).

(d) By (a) the two polytopes have the same number of lattice points in every dilate, thus the same Ehrhart polynomial,
whose leading coefficient is the volume.
\end{proof}

In the subsequent result we provide the count for the number facets in terms of the maximal chains.

\begin{theorem}\label{thm:chainfacets}
$\mathcal{Q}(P)$ is full dimensional, and its facets are given by the inequalities $y_a\ge0$ $(a\in P)$ and
$\sum_{a\in K}y_a\le1$ ($K$ a maximal chain of $P$). Therefore, $\mathcal{Q}(P)$ has $n+\operatorname{mc}(P)$ facets, where
$\operatorname{mc}(P)$ is the number of maximal chains.
\end{theorem}

\begin{proof}[Proof]
The vectors $\mathbf{0}$ and $\varepsilon_a$ lie in $\mathcal{Q}(P)$, so it is full dimensional, and the listed
inequalities imply all chain inequalities. The face $y_a=0$ contains the $n$ affinely independent points $\mathbf{0}$
and $\varepsilon_b$, $b\ne a$. For a maximal chain $K$, the face $\sum_Ky=1$ contains $\boldsymbol{\chi}_{\{c\}}$ for
$c\in K$ and $\boldsymbol{\chi}_{\{c,k(c)\}}$ for $c\notin K$, where $k(c)\in K$ is incomparable with $c$ (it exists by
maximality of $K$); these $n$ vectors are linearly independent and lie in an affine hyperplane not containing
$\mathbf{0}$. Distinct inequalities define distinct facets. See~\cite{b28}.
\end{proof}

\subsection{Comparing the two polytopes}

For $v\in P$ let $f(v)$ be the number of maximal chains of the subposet ${\downarrow}v$, and let
$u(v)=\max(1,|\operatorname{up}(v)|)$ be the number of upper covers of $v$ in $\hat P$.

\begin{lemma}\label{lem:facetdiff}
$\#\{\text{facets of }\mathcal{Q}(P)\}-\#\{\text{facets of }\cO(P)\}=\sum_{v\in P}\bigl(f(v)-1\bigr)\bigl(u(v)-1\bigr)\ \ge0.$
\end{lemma}

\begin{proof}
Let $\Gamma$ be the Hasse diagram of $\hat P$, directed upwards, with $V=n+2$ nodes and $E$ arcs. By
Theorem~\ref{thm:facets}, $\cO(P)$ has $E$ facets. Maximal chains of $P$ are the directed $\hat0$--$\hat1$ paths of
$\Gamma$; let $g$ be their number, so $\mathcal{Q}(P)$ has $n+g$ facets (Theorem~\ref{thm:chainfacets}). For a node $v$
let $F(v)$ be the number
of directed paths from $\hat0$ to $v$ (so $F(\hat0)=1$, $F(v)=f(v)$ for $v\in P$, $F(\hat1)=g$) and $\operatorname{out}(v)$
its out-degree (so $\operatorname{out}(\hat0)=\#\min(P)$, $\operatorname{out}(v)=u(v)$ for $v\in P$). Every path to
$w\ne\hat0$ ends with an arc $(v,w)$, so $F(w)=\sum_{(v,w)}F(v)$; summing over $w\ne\hat0$,
\[
\sum_{v\ne\hat1}F(v)\operatorname{out}(v)=\sum_{\text{arcs }(v,w)}F(v)=\sum_{w\ne\hat0}F(w)=g+\sum_{w\in P}F(w).
\]
Since also $\sum_{v\ne\hat1}F(v)=1+\sum_{w\in P}F(w)$, subtraction gives
$g-1=\sum_{v\ne\hat1}F(v)\bigl(\operatorname{out}(v)-1\bigr)$. On the other hand $\sum_{v\ne\hat1}\operatorname{out}(v)=E$
and there are $n+1$ nodes $v\ne\hat1$, so $E-n-1=\sum_{v\ne\hat1}(\operatorname{out}(v)-1)$. Subtracting, and using
$F(\hat0)=1$,
\[
n+g-E=\sum_{v\ne\hat1}\bigl(F(v)-1\bigr)\bigl(\operatorname{out}(v)-1\bigr)=\sum_{v\in P}\bigl(f(v)-1\bigr)\bigl(u(v)-1\bigr).
\]
All terms are $\ge0$ because $f(v)\ge1$ and $u(v)\ge1$.
\end{proof}

Let $\mathbf{X}$ denote the five element poset $\{\xi,\mu<\delta<\varphi,\psi\}$ with $\xi\parallel\mu$ and
$\varphi\parallel\psi$. We say $P$ \emph{contains} $\mathbf{X}$ if some five elements of $P$ form an induced subposet
isomorphic to $\mathbf{X}$.

\begin{lemma}\label{lem:X}
$P$ contains $\mathbf{X}$ if and only if some $v\in P$ has at least two upper covers and ${\downarrow}v$ is not a chain.
Moreover ${\downarrow}v$ is a chain if and only if $f(v)=1$.
\end{lemma}

\begin{proof}
If ${\downarrow}v$ contains incomparable $a,b$, a maximal chain of ${\downarrow}v$ through $a$ and one through $b$ are
distinct (a chain cannot contain both), so $f(v)\ge2$; if ${\downarrow}v$ is a chain it is its own unique maximal
chain. Suppose $v$ has distinct upper covers $c_1,c_2$ and ${\downarrow}v$ contains incomparable $a,b$. Then $a,b\ne v$ (each is
comparable with $v$), so $a,b<v<c_1,c_2$; $c_1\parallel c_2$ since both cover $v$. The remaining comparabilities
$(a,b<c_1,c_2)$ follow by transitivity and hold in $\mathbf{X}$, so these elements form an induced $\mathbf{X}$. Conversely let $\{\xi,\mu<\delta<\varphi,\psi\}$ be an induced $\mathbf{X}$. Among the elements $w$ with $\delta\le w$,
$w\le\varphi$ and $w\le\psi$ choose a maximal one, $v$. Then $\xi,\mu\in{\downarrow}v$, so ${\downarrow}v$ is not a
chain. Since $\varphi\parallel\psi$, $v\ne\varphi$ and $v\ne\psi$, so $v<\varphi$ and $v<\psi$; choose upper covers
$c_1\le\varphi$ and $c_2\le\psi$ of $v$. If $c_1=c_2$, this element lies between $\delta$ and both $\varphi,\psi$,
contradicting the maximality of $v$. Therefore, $v$ has two upper covers.
\end{proof}

\begin{theorem}\label{thm:hibili}
For a finite poset $P$ the following are equivalent:
\begin{enumerate}[(a)]
\item $\cO(P)$ and $\mathcal{Q}(P)$ are unimodularly equivalent, that is,  $\mathcal{Q}(P)=T(\cO(P))$ for an affine map
$T(x)=Mx+w$ with $M$ an integer matrix of determinant $\pm1$ and $w$ an integer vector;
\item $\cO(P)$ and $\mathcal{Q}(P)$ have the same number of facets;
\item $P$ does not contain $\mathbf{X}$;
\item every $v\in P$ with at least two upper covers has ${\downarrow}v$ a chain.
\end{enumerate}
\end{theorem}

\begin{proof} We prove the equivalence of the following statements:

(a) implies (b): an affine bijection maps faces to faces and preserves dimensions.

(b) holds if and only if (d) holds: by
Lemma~\ref{lem:facetdiff} the difference of facet numbers is a sum of nonnegative terms, which vanishes if and only if
$(f(v)-1)(u(v)-1)=0$ for all $v$, that is, (by Lemma~\ref{lem:X}) if and only if every $v$ with $u(v)\ge2$ has ${\downarrow}v$ a
chain.

(c) holds if and only if (d) holds is Lemma~\ref{lem:X}.

(d) implies (a). Let $U=\{v\in P:{\downarrow}v\text{ is a chain}\}$. It is an ideal of $P$ (if $w\le v\in U$ then
${\downarrow}w\subseteq{\downarrow}v$), every $v\in U$ has at most one lower cover $v^-$, and by (d) every $v\notin U$
has at most one upper cover $v^+$. Define $T:\R^P\to\R^P$ by
\[
T(x)_v=\begin{cases}
x_{v^-}-x_v & v\in U\text{ not minimal},\\
1-x_v & v\in U\text{ minimal},\\
x_v-x_{v^+} & v\notin U\text{ not maximal},\\
x_v & v\notin U\text{ maximal}.
\end{cases}
\]

\emph{Unimodularity.} List the elements of $U$ by a linear extension, followed by the elements of $P\setminus U$ in the
reverse of a linear extension. The row of $T$ for $v\in U$ involves $x_v$ (coefficient $-1$) and possibly $x_{v^-}$,
which comes earlier. The row for $v\notin U$ involves $x_v$ (coefficient $+1$) and possibly $x_{v^+}$; since
$P\setminus U$ is a filter, $v^+\notin U$, and $v^+>v$ comes earlier in the reversed order. So the linear part of $T$ is
triangular with diagonal entries $\pm1$ and integer entries, and the translation part is a $0/1$ vector.

\emph{Vertices.} Let $I$ be an ideal. For $v\notin U$, $T(\boldsymbol{\chi}_I)_v=1$ if and only if $v\in I$ and $v^+\notin I$ (or
$v$ maximal), if and only if $v\in\max(I)$; otherwise it is $0$ (as $v^+\in I$ forces $v\in I$). For $v\in U$,
$T(\boldsymbol{\chi}_I)_v=1$ if and only if $v\notin I$ and $v^-\in I$ (or $v$ minimal), if and only if $v$ is a minimal element of the filter
$P\setminus I$; otherwise it is $0$. Thus, $T(\boldsymbol{\chi}_I)=\boldsymbol{\chi}_{A(I)}$ with
$A(I)=\bigl(\max(I)\setminus U\bigr)\cup\bigl(\min(P\setminus I)\cap U\bigr).$
$A(I)$ is an antichain: both parts are antichains, and if $x\in\max(I)\setminus U$, $y\in\min(P\setminus I)\cap U$, then
$x\le y$ would give $x\in U$ ($U$ is an ideal), and $y\le x$ would give $y\in I$. As $T$ is injective, $I\mapsto A(I)$ is
injective, and since ideals and antichains are equinumerous (via $I\mapsto\max(I)$), it is a bijection onto the set of
antichains. Therefore
$T(\cO(P))=\conv\{T(\boldsymbol{\chi}_I)\}=\conv\{\boldsymbol{\chi}_A\}=\mathcal{Q}(P)$ by Theorems~\ref{thm:vertices}
and~\ref{thm:transfer}-(c).
\end{proof}

\begin{remark}\label{rem:hibili}
The equivalence (a) holds if and only if (b) holds, and (b) holds if and only if (c) holds is due to Hibi and Li~\cite{b13}; the proof above, with the
facet difference formula of Lemma~\ref{lem:facetdiff} and the explicit triangular map $T$, is self-contained. The
formula of Lemma~\ref{lem:facetdiff} also quantifies the failure: each element $v$ contributes $(f(v)-1)(u(v)-1)$ extra
facets to $\mathcal{Q}(P)$.
\end{remark}

We conclude this section with the following interesting result.

\begin{theorem}\label{thm:unimod}
Let $d_1=\lambda_1$ be the largest part of $\lambda$. The following are equivalent:
\begin{enumerate}[(a)]
\item the orbit code polytope $\conv(\C_\lambda)$ and the representative code polytope $\conv(\mathcal{R}_\lambda)$ are
unimodularly equivalent;
\item they have the same number of facets;
\item $\Pl$ does not contain $\mathbf{X}$;
\item $\Dl\subseteq\{1,2,d_1-1,d_1\}$ and $\{2,3,4\}\not\subseteq\Dl$.
\end{enumerate}
\end{theorem}

\begin{proof}
(a) holds if and only if (b) holds and (b) holds if and only if (c) holds is Theorem~\ref{thm:hibili} together with Theorems~\ref{thm:main8}-(a)
and~\ref{thm:transfer}-(c). We prove (c) holds if and only if (d) holds in the planar model of Proposition~\ref{prop:planar}, writing
points as $(s,h)$ and using Proposition~\ref{prop:planar}-(a) in the form: two points $u=(s_1,h_1)\in\Delta_l$ and
$w=(s_2,h_2)\in\Delta_m$ with $l>m$ are incomparable if and only if $s_1<s_2$ and $h_1>h_2$ (indeed $s_1<s_2<s_1+(l-m)$ is
equivalent to $s_1<s_2$ and $s_1+l>s_2+m$).

\emph{(c) implies (d).} Suppose (d) fails. If some $m\in D$ satisfies $3\le m\le d_1-2$, consider
$z=(-1,m-1)\in\Delta_m,\ u=(m-1-d_1,m-1)\in\Delta_{d_1},\ w=(-2,m-2)\in\Delta_m, u'=(-1,d_1-1)\in\Delta_{d_1},\ w'=(0,m)\in\Delta_m.$
All five points lie in $\Pi_D$: for $z$ and $w$ this uses $m\ge3$, for $u$ it uses $1-d_1\le m-1-d_1\le0$. We have
$u,w\le z$ (coordinatewise), $u\parallel w$ (as $m-1-d_1<-2$ and $m-1>m-2$), $z\le u',w'$ (as $d_1-1\ge m-1$ and
$m\ge m-1$), and $u'\parallel w'$ (as $-1<0$ and $d_1-1>m$). The remaining relations $u,w\le u',w'$ follow by
transitivity, so these five points form an induced $\mathbf{X}$. If $\{2,3,4\}\subseteq D$, the points
$u=(-2,2)\in\Delta_4$, $w=(-1,1)\in\Delta_2$, $z=(-1,2)\in\Delta_3$, $u'=(-1,3)\in\Delta_4$, $w'=(0,2)\in\Delta_2$ form an
induced $\mathbf{X}$ in the same way.

\emph{(d) implies (c).} Assume (d) holds and suppose that $\{u,w<z<u',w'\}$ is an induced $\mathbf{X}$, with
$z=(s,h)\in\Delta_d$. Write $u=(s_1,h_1)\in\Delta_l$, $w=(s_2,h_2)\in\Delta_m$ with $l>m$ (so $s_1<s_2$, $h_1>h_2$), and
$u'=(s_1',h_1')\in\Delta_{l'}$, $w'=(s_2',h_2')\in\Delta_{m'}$ with $l'>m'$ (so $s_1'<s_2'$, $h_1'>h_2'$). By
Proposition~\ref{prop:planar}-(a), $l-m\ge2$ and $l'-m'\ge2$, thus, $m,m'\le d_1-2$; the only elements of
$\{1,2,d_1-1,d_1\}$ that are $\le d_1-2$ lie in $\{1,2\}$, so $m,m'\in\{1,2\}$. Since $u\le z$, $h\ge h_1>h_2\ge1$, so
$h\ge2$; since $z\le w'$, $h_2'\ge h\ge2$, while $h_2'=s_2'+m'\le m'\le2$. Thus, $m'=2$, $h=h_2'=2$ and $s_2'=0$. Then,
$h_1\le h=2$ and $h_1>h_2\ge1$ give $h_1=2$ and $h_2=1$. Next, $s\le s_1'<s_2'=0$ (as $z\le u'$), so $s\le-1$, and
$s_2\le s\le-1$ (as $w\le z$); since $w=(s_2,1)\in\Delta_m$ we have $s_2=1-m$, so $m=2$ and $s_2=s=-1$. Thus,
$z=(-1,2)$ and $d=3\in D$. Since $3\notin\{1,2\}$, (d) forces $3\in\{d_1-1,d_1\}$, that is,  $d_1\in\{3,4\}$. Finally,
$s_1<s_2=-1$ gives $l=h_1-s_1\ge4$, so $d_1\ge4$; therefore $d_1=4$ and $\{2,3,4\}\subseteq D$, contradicting (d).
\end{proof}

\begin{example}\label{ex:53}
For $\lambda=(5,3)$ we have $3\notin\{1,2,4,5\}$, and indeed $\cO(P_{(5,3)})$ has $14$ facets whereas
$\mathcal{Q}(P_{(5,3)})$ has $16$ ($8$ nonnegativity facets and $8$ maximal chains). By Lemma~\ref{lem:facetdiff} the
difference $2$ is $\sum_v(f(v)-1)(u(v)-1)$, and in the planar model exactly two elements contribute. The element
$(-2,3)\in\Delta_5$ has the upper covers $(-1,4)$ and $(0,3)$, and
${\downarrow}(-2,3)=\{(-4,1),(-3,2),(-2,1),(-2,3)\}$ has the two maximal chains through $(-3,2)$ and through $(-2,1)$;
so it contributes $(2-1)(2-1)=1$. The element $(-1,2)\in\Delta_3$ has the same two upper covers, and
${\downarrow}(-1,2)=\{(-4,1),(-3,2),(-2,1),(-1,2)\}$ again has two maximal chains, contributing $1$. For
$\lambda=(4,3,2)$ the polytopes have $12$ and $13$ facets. For $\lambda=(5,2)$, $(4,2,1)$, $(3,1)$ and $(4,2)$ the
numbers of facets agree $(11,11,6,10)$, and both polytopes have the same normalised volume $e(\Pl)$ $(8,8,2,4)$, in
accordance with Theorem~\ref{thm:transfer}-(d).
\end{example}

\begin{corollary}\label{cor:twopartsunimod}
If $\lambda$ has exactly two distinct parts $l>m$, then the orbit and representative polytopes are unimodularly
equivalent if and only if $m\le2$ or $l-m=1$.
\end{corollary}

\begin{proof}
For $D=\{l,m\}$ we have $\{2,3,4\}\not\subseteq D$, and condition (d) of Theorem~\ref{thm:unimod} says
$m\in\{1,2,l-1\}$.
\end{proof}

\section{Applications}\label{sec:appl}

In this section we turn the structural results into applications to decoding and counting. The compact description of
the orbit code polytope by its facets shows that maximum-likelihood decoding of orbit codes is an exact linear program
and, more efficiently, a single minimum cut computation; we illustrate the decoder on a worked example. We then discuss
soft projection onto the code polytope and treat specific channels and modulation schemes used in communications: the
Z-channel, the binary erasure channel, thermometer codes with bubble correction, and phase shift keying with set
partitioning. We then determine the rates of orbit codes and explain what makes these codes significant, and finally
discuss subcodes with larger minimum distance and the counting of flags of orbits through volumes and Ehrhart
polynomials.

\subsection{Maximum-likelihood decoding of orbit codes is a linear program}

Suppose that the codeword $\boldsymbol{\chi}_I$ of an orbit is transmitted, one bit per element of $\Pl$, over a
memoryless binary-input channel, and that $\mathbf{y}=(y_x)_{x\in\Pl}$ is received. With $\gamma$ as in~\eqref{eq:ml},
ML decoding asks for
$\widehat I\in\arg\min_{I\in J(\Pl)}\langle\gamma,\boldsymbol{\chi}_I\rangle=\arg\min_{I\in J(\Pl)}\sum_{x\in I}\gamma_x.$
(If all orbits are a priori equally likely this is also the MAP decoder for the orbit.)

\begin{theorem}\label{thm:mlLP}
For every $\gamma\in\R^{\Pl}$, the linear program
$ \text{minimise } \langle\gamma,x\rangle \ \text{subject to}\ x_z-x_w\ge0\ (z\lessdot w),\ x_{\hat m}\le1,\
x_{\hat M}\ge0 $
has $n_\lambda$ variables and $\kappa(\lambda)+2$ constraints, its constraint matrix is totally unimodular, all vertices
of its feasible region are orbit codewords, and every optimal vertex is an ML codeword. In particular orbit codes have no
pseudocodewords: the LP relaxation of Feldman et al.\ is exact.
\end{theorem}

\begin{proof}
By Theorem~\ref{thm:main8}-(b) the feasible region is $\cO(\Pl)=\conv(\C_\lambda)$, whose vertices are the codewords
(Theorem~\ref{thm:vertices}); a linear function attains its minimum over a polytope at a vertex, and the minimum over the
vertices is the ML value. For total unimodularity, every row of the constraint matrix is either
$\varepsilon_z-\varepsilon_w$ or $\pm\varepsilon_x$; so every row has at most one entry $+1$, at most one entry $-1$,
and zeros elsewhere. Such a matrix $A$ is totally unimodular: let $B$ be a square submatrix; we show
$\det B\in\{0,\pm1\}$ by induction on its size. Each row of $B$ again has at most one $+1$ and one $-1$. If some row of
$B$ is zero, $\det B=0$. If some row has exactly one nonzero entry, expanding along it reduces to a smaller submatrix.
Otherwise every row of $B$ contains exactly one $+1$ and one $-1$, so the columns of $B$ sum to the zero vector and
$\det B=0$. By Cramer's rule every vertex of $\{x:Ax\ge b\}$ with $b$ integral is integral \cite[Section 19]{b26},
which gives an independent proof that all vertices are $0/1$ vectors.
\end{proof}

For linear codes, by contrast, the code polytope typically has exponentially many facets, and LP decoding uses a
relaxation whose fractional vertices cause decoding failures~\cite{b10}. Theorem~\ref{thm:mlLP} shows that orbit codes
are an example of a natural non-linear family for which the exact code polytope has a compact description:
$\kappa(\lambda)+2\le3n_\lambda$ inequalities in dimension $n_\lambda$ (Theorem~\ref{thm:covers}).

\subsection{A minimum cut decoder}

The minimisation of a modular function over the order ideals of a poset is a \emph{closure problem}, which
Picard~\cite{b22} reduced to a minimum cut. We spell this out for orbit codes.

\begin{theorem}\label{thm:mincut}
Given $\gamma\in\R^{\Pl}$, let $N_\gamma$ be the network with node set $\Pl\cup\{s,t\}$ and arcs given by

(i) $s\to x$ of capacity $-\gamma_x$ for every $x$ with $\gamma_x<0$;

(ii) $x\to t$ of capacity $\gamma_x$ for every $x$ with $\gamma_x>0$;

(iii) $w\to z$ of capacity $+\infty$ for every cover $z\lessdot w$ of $\Pl$.

For an $s$--$t$ cut $(S,T)$ of finite capacity, $I=S\setminus\{s\}$ is an order ideal of $\Pl$ and
\[
\operatorname{cap}(S,T)=\sum_{x\in I}\gamma_x+\sum_{x:\gamma_x<0}|\gamma_x|.
\]
Conversely every ideal $I$ arises from the finite cut $S=\{s\}\cup I$. Therefore, a minimum cut of $N_\gamma$ yields an ML
codeword of $\C_\lambda$, and ML decoding of $\C_\lambda$ can be carried out with one maximum flow computation on a
network with $n_\lambda+2$ nodes and at most $\kappa(\lambda)+n_\lambda$ arcs, for example in $O(n_\lambda^3)$ time by the
push--relabel algorithm~\cite{b1}.
\end{theorem}

\begin{proof}
If $(S,T)$ has finite capacity, no infinite arc goes from $S$ to $T$; thus if $w\in I$ and $z\lessdot w$ then $z\in I$.
Since every relation $z\le w$ is a chain of covers, $I$ is down-closed. The arcs from $S$ to $T$ of finite capacity are
the arcs $s\to x$ with $x\notin I$, $\gamma_x<0$, and the arcs $x\to t$ with $x\in I$, $\gamma_x>0$. Therefore,
\[
\operatorname{cap}(S,T)=\sum_{x\notin I,\gamma_x<0}|\gamma_x|+\sum_{x\in I,\gamma_x>0}\gamma_x
=\sum_{x\in I}\gamma_x+\sum_{x\in I,\gamma_x<0}|\gamma_x|+\sum_{x\notin I,\gamma_x<0}|\gamma_x|,
\]
which is the stated formula. Conversely if $I$ is an ideal, no infinite arc leaves $\{s\}\cup I$ (an arc $w\to z$ with
$w\in I$ has $z\le w$, so $z\in I$). The second sum in the formula does not depend on $I$, so minimum cuts correspond to
ML ideals. Finally $n_\lambda\le\binom{\lambda_1+1}{2}$ and the number of arcs is at most
$\kappa(\lambda)+n_\lambda\le4n_\lambda$.
\end{proof}

\begin{example}\label{ex:decode31}
Take $\lambda=(3,1)$ and label the elements of $\Pl$ as $a=(2,3)$, $b=(1,3)$, $c=(0,1)$, $d=(0,3)$, so that $a<b<d$,
$a<c<d$ and $b\parallel c$. Suppose the log-likelihood ratios are
$\gamma=(\gamma_a,\gamma_b,\gamma_c,\gamma_d)=(-0.8,\ 1.2,\ -2.0,\ -0.5)$. The six codewords have costs
\[
0000\mapsto0,\ \ 1000\mapsto-0.8,\ \ 1100\mapsto0.4,\ \ 1010\mapsto-2.8,\ \ 1110\mapsto-1.6,\ \ 1111\mapsto-2.1,
\]
so the ML codeword is $1010$, the ideal $\{a,c\}$ with $\max=\{(0,1)\}$: the decoder declares that the transmitted
element lays in the orbit of $(0,1)\in\Z/p^3\Z\oplus\Z/p\Z$ (for $p=2$ this is the orbit $\{(0,1),(4,1)\}$). In the network
$N_\gamma$ the arcs are $s\to a$ $(0.8)$, $s\to c$ $(2.0)$, $s\to d$ $(0.5)$, $b\to t$ $(1.2)$ and infinite arcs
$b\to a$, $c\to a$, $d\to b$, $d\to c$. The cut $S=\{s,a,c\}$ has capacity $0.5$ (only $s\to d$ crosses), which equals
$-2.8+(0.8+2.0+0.5)$; every other finite cut is larger, for example, $S=\{s,a,b,c,d\}$ has capacity $1.2=-2.1+3.3$. Note that
the hard-decision word obtained by thresholding $\gamma$ is $1011$, which is not a codeword (it contains $d$ but not
$b$).
\end{example}

\begin{corollary}\label{cor:bsc}
For the binary symmetric channel with crossover probability $\varepsilon<\frac12$, nearest-codeword decoding of
$\C_\lambda$ (that is, finding an orbit whose ideal $I$ minimises $|I\triangle Y|$ for a received set $Y\subseteq\Pl$) is
solved by Theorem~\ref{thm:mincut} with $\gamma_x=-1$ for $x\in Y$ and $\gamma_x=+1$ for $x\notin Y$.
\end{corollary}

\begin{proof}
For the BSC, $\gamma_x=\pm\log\frac{1-\varepsilon}{\varepsilon}$, and $\sum_{x\in I}\gamma_x$ is a positive multiple of
$|I\setminus Y|-|I\cap Y|=|I\triangle Y|-|Y|$.
\end{proof}

\subsection{Soft projection and isotonic regression}

A soft decoder may wish to replace a real vector $y\in\R^{\Pl}$ of bit reliabilities by the nearest point of the code
polytope in Euclidean distance. Since $\cO(\Pl)$ is the set of order-reversing functions $\Pl\to[0,1]$, this nearest
point is the solution of a bounded (antitone) isotonic regression problem with respect to $\Pl$, a convex quadratic
program over the explicit constraints of Theorem~\ref{thm:main8}(b); see~\cite{b25} for isotonic regression and its
algorithms. When $\conv(\C_\lambda)$ is a simplex, that is, $\Dl\subseteq\{\lambda_1,\lambda_1-1\}$
(Theorem~\ref{thm:main8}-(d)), $\Pl$ is a chain and the problem is the classical one solved by the pool-adjacent-violators
algorithm~\cite{b25}. Rounding the result at $\frac12$ returns an ideal, because level sets of an order-reversing
function are ideals (proof of Theorem~\ref{thm:vertices}).

\subsection{The Z-channel}

In the binary \emph{Z-channel} (asymmetric channel) with crossover probability $q\in(0,1)$, a transmitted $0$ is always
received as $0$ while a transmitted $1$ is received as $0$ with probability $q$, independently in each position. This is
a standard model for optical communication with on--off keying and for storage media in which charge can leak but not
be created. Orbit codes are particularly well adapted to this channel, because their codewords are closed under taking
unions and intersections of supports.

\begin{theorem}\label{thm:zchannel}
Let the codeword $\boldsymbol{\chi}_I$ of an orbit be transmitted over the Z-channel with crossover probability
$q\in(0,1)$, and let $Y\subseteq\Pl$ be the support of the received word.
\begin{enumerate}[(a)]
\item $Y\subseteq I$, and the maximum-likelihood codeword is unique and equal to $\boldsymbol{\chi}_{{\downarrow}Y}$; it
can be computed with $O(n_\lambda+\kappa(\lambda))$ operations.
\item The decoder of (a) returns the transmitted orbit if and only if $\max(I)\subseteq Y$. Consequently
$ \Pr[\text{correct decoding}\mid I]=(1-q)^{|\max(I)|}\ \ge\ (1-q)^{\omega(\Dl)},$
where $|\max(I)|$ is the number of nonzero coordinates of the canonical representative $a_I$.
\item If all orbits are equally likely, the average probability of correct decoding is
$ \overline P_c=\frac1{N(\lambda)}\sum_A(1-q)^{|A|}, $
the sum running over all antichains $A$ of $\Pl$.
\item An error is detected (the received support is not an ideal) unless $Y$ is an ideal; an undetected error occurs if
and only if $Y$ is an ideal different from $I$.
\end{enumerate}
\end{theorem}

\begin{proof}
(a) Positions outside $I$ are received as $0$, so $Y\subseteq I$. For an ideal $J$ the likelihood of $Y$ is $0$ if
$Y\not\subseteq J$, and $(1-q)^{|Y|}q^{|J\setminus Y|}$ if $Y\subseteq J$. An ideal contains $Y$ if and only if it
contains ${\downarrow}Y$, and among the ideals containing ${\downarrow}Y$ the quantity $|J\setminus Y|=|J|-|Y|$ is
minimised exactly by $J={\downarrow}Y$. Since $0<q<1$, the likelihood is a strictly decreasing function of
$|J\setminus Y|$ on this set, so ${\downarrow}Y$ is the unique maximiser (note that ${\downarrow}Y\subseteq I$ is itself
a codeword). The set ${\downarrow}Y$ is obtained by a graph search from $Y$ along the downward cover relations of $\Pl$,
which visits each element and each cover at most once.

(b) Suppose $\max(I)\subseteq Y$. Then $I={\downarrow}\max(I)\subseteq{\downarrow}Y\subseteq I$, so ${\downarrow}Y=I$.
Conversely suppose ${\downarrow}Y=I$ and let $x\in\max(I)$; then $x\le y$ for some $y\in Y\subseteq I$, and maximality of
$x$ in $I$ gives $y=x$, so $x\in Y$. Each element of $\max(I)\subseteq I$ is received as $1$ with probability $1-q$,
independently, so the probability that $\max(I)\subseteq Y$ is $(1-q)^{|\max(I)|}$. The bound follows from
Theorem~\ref{thm:width}, since $\max(I)$ is an antichain, and $|\max(I)|=|S(a_I)|$ is the number of nonzero coordinates
of $a_I$.

(c) Average (b) over the $N(\lambda)$ ideals and use the bijection $I\mapsto\max(I)$ between ideals and antichains.

(d) The decoder output ${\downarrow}Y$ equals $Y$ if and only if $Y$ is an ideal. If $Y$ is not an ideal, then $Y$ is
not a codeword, so an error is detected. If $Y$ is an ideal, then it is a codeword and the decoder returns it; this is
an error exactly when $Y\ne I$.
\end{proof}

\begin{example}\label{ex:z31}
For $\lambda=(3,1)$ the antichains of $\Pl$ are $\emptyset$, the four singletons and $\{(1,3),(0,1)\}$
(Example~\ref{ex:31}). Thus $\overline P_c=\frac16\bigl(1+4(1-q)+(1-q)^2\bigr)$, and the worst case is the orbit of
$(p,1)$, whose canonical representative has two nonzero coordinates, with $\Pr[\text{correct}]=(1-q)^2$. For every
cyclic group, and more generally whenever $\Dl\subseteq\{\lambda_1,\lambda_1-1\}$, the width is $1$ and every orbit is
decoded correctly with probability at least $1-q$.
\end{example}

\begin{remark}\label{rem:reverseZ}
For the \emph{reverse} Z-channel, in which $0$ is received as $1$ with probability $q$ and $1$ is always received
correctly, the same argument applied to complements gives: the received support $Y$ contains $I$, the unique ML codeword
is the largest ideal contained in $Y$, namely $\Pl\setminus{\uparrow}(\Pl\setminus Y)$, and it is correct with
probability $(1-q)^{|\min(\Pl\setminus I)|}$. Indeed $J\mapsto\Pl\setminus J$ is a bijection from ideals of $\Pl$ to
ideals of the dual poset, and complementing all bits turns the reverse Z-channel into the Z-channel.
\end{remark}

\subsection{The binary erasure channel}

In the binary erasure channel with erasure probability $\varepsilon\in(0,1)$ each bit is independently either received
correctly or replaced by an erasure symbol. Let $Y_1$ and $Y_0$ be the sets of positions received as $1$ and as $0$.
For an ideal $I$ write $\partial I=\max(I)\cup\min(\Pl\setminus I)$; these are exactly the positions whose value can be
flipped to give another codeword.

\begin{theorem}\label{thm:erasure}
Let $\boldsymbol{\chi}_I$ be transmitted over the binary erasure channel.
\begin{enumerate}[(a)]
\item The codewords consistent with the received word are the $\boldsymbol{\chi}_J$ with
${\downarrow}Y_1\subseteq J\subseteq\Pl\setminus{\uparrow}Y_0$; they form an interval of the distributive lattice
$J(\Pl)$ which contains $I$, and all of them have the same likelihood.
\item The transmitted orbit is determined uniquely if and only if no position of $\partial I$ is erased. Thus,
$\Pr[\text{unique decoding}\mid I]=(1-\varepsilon)^{|\partial I|},$
and $|\partial I|$ is the degree of $I$ in the Hasse diagram of $J(\Pl)$, that is, the number of orbits obtained from the
orbit of $I$ by a single step of degeneration or of its reverse.
\end{enumerate}
\end{theorem}

\begin{proof}
(a) A codeword $\boldsymbol{\chi}_J$ is consistent if and only if $Y_1\subseteq J$ and $J\cap Y_0=\emptyset$. For an
ideal $J$, the first condition is equivalent to ${\downarrow}Y_1\subseteq J$, and the second to
$J\cap{\uparrow}Y_0=\emptyset$: if $z\in J$ and $z\ge y$ with $y\in Y_0$, then $y\in J$. The set of ideals between two
fixed ideals is an interval of $J(\Pl)$, and it contains $I$ because the received non-erased bits agree with
$\boldsymbol{\chi}_I$. The likelihood of the received word given a consistent $\boldsymbol{\chi}_J$ is
$\varepsilon^e(1-\varepsilon)^{n_\lambda-e}$, where $e$ is the number of erasures, independently of $J$.

(b) Always ${\downarrow}Y_1\subseteq I\subseteq\Pl\setminus{\uparrow}Y_0$, so by (a) decoding is unique if and only if
${\downarrow}Y_1=I$ and ${\uparrow}Y_0=\Pl\setminus I$. As in the proof of Theorem~\ref{thm:zchannel}-(b),
${\downarrow}Y_1=I$ if and only if $\max(I)\subseteq Y_1$, that is, no element of $\max(I)$ is erased; dually
${\uparrow}Y_0=\Pl\setminus I$ if and only if no element of $\min(\Pl\setminus I)$ is erased. The two sets are disjoint
and the erasures are independent, which gives the probability. Finally $I\setminus\{x\}$ is an ideal if and only if
$x\in\max(I)$, and $I\cup\{x\}$ (with $x\notin I$) is an ideal if and only if $x\in\min(\Pl\setminus I)$; so the
neighbours of $I$ in the Hasse diagram of $J(\Pl)$ are in bijection with $\partial I$.
\end{proof}

When decoding is not unique, Theorem~\ref{thm:erasure}(a) still gives the exact list of candidate orbits. Their number
is the number of order ideals of the induced subposet $Q=\Pl\setminus({\uparrow}Y_0\cup{\downarrow}Y_1)$: the map
$J\mapsto J\setminus{\downarrow}Y_1$ is a bijection from the ideals $J$ with
${\downarrow}Y_1\subseteq J\subseteq\Pl\setminus{\uparrow}Y_0$ onto the ideals of $Q$, with inverse
$K\mapsto{\downarrow}Y_1\cup K$. (If $K$ is an ideal of $Q$, $z\in K$ and $w\le z$, then $w\notin{\uparrow}Y_0$ because
$z\notin{\uparrow}Y_0$, so either $w\in{\downarrow}Y_1$ or $w\in Q$ and then $w\in K$.)

\subsection{Thermometer codes and bubble correction}

For $\lambda=(k)$, and more generally whenever $\Pl$ is a chain, list the coordinates along the chain starting from its
minimum. The orbit code then consists of the $n+1$ words $1^j0^{n-j}$, $0\le j\le n$: it is the \emph{thermometer}
(unary) code. Thermometer codes are the native output format of flash analogue-to-digital converters, in which a bank
of $n$ comparators with increasing thresholds reports which thresholds the input exceeds; noise and metastability
produce non-thermometer outputs (``bubbles''), which have to be corrected before conversion to binary~\cite{b24}. The
orbit code of a general group $\Apl$ is a poset analogue of the thermometer code, in which the bits are required to be
monotone along the partial order $\Pl$ rather than along a chain, and Theorems~\ref{thm:mlLP} and~\ref{thm:mincut}
provide exact soft and hard bubble correction for it. On a chain the decoder is particularly simple.

\begin{proposition}\label{prop:thermo}
Let $\Pl$ be a chain $x_1<x_2<\cdots<x_n$ and let $y\in\{0,1\}^n$ be received, with prefix sums $S_j=\sum_{i\le j}y_i$.
Then the Hamming distance from $y$ to the thermometer word $1^j0^{n-j}$ (the codeword of the ideal
$\{x_1,\dots,x_j\}$) is $j-2S_j+S_n$. Therefore, nearest-codeword decoding, which is ML decoding on the binary symmetric
channel, amounts to minimising $j-2S_j$ over $0\le j\le n$ and takes $O(n)$ operations; for soft information $\gamma$
the ML ideal minimises the prefix sums $\sum_{i\le j}\gamma_i$.
\end{proposition}

\begin{proof}
The word $1^j0^{n-j}$ disagrees with $y$ in the positions $i\le j$ with $y_i=0$, of which there are $j-S_j$, and in the
positions $i>j$ with $y_i=1$, of which there are $S_n-S_j$. The ML statement is the specialisation of
Theorem~\ref{thm:mlLP}: the cost of the ideal $\{x_1,\dots,x_j\}$ is $\sum_{i\le j}\gamma_i$. All prefix sums are
computed in one pass.
\end{proof}

\subsection{Phase shift keying and set partitioning}

A signal set is \emph{matched} to a group $A$ if it is labelled by $A$ so that the Euclidean distance between the signals
with labels $a,b$ depends only on $a-b$~\cite{b16}. The basic example is $M$-ary phase shift keying (PSK) with the
natural labelling $s(x)=e^{2\pi ix/M}$, $x\in\Z/M\Z$, which is matched to the cyclic group. Multiplication by a unit is
in general not an isometry of the PSK constellation (for $M=8$ the unit $3$ maps the pair $s(0),s(1)$ at distance
$2\sin(\pi/8)$ to the pair $s(0),s(3)$ at distance $2\sin(3\pi/8)$). Nevertheless, the automorphism orbit of the label
difference controls the worst-case distance exactly, and its orbit codeword records the level of the pair in
Ungerboeck's set partitioning~\cite{b31}.

\begin{proposition}\label{prop:psk}
Let $M=2^k$ and $s(x)=e^{2\pi ix/M}$ on $\Z/M\Z$. For $0\le v\le k-1$ put $\Delta_v=2\sin(\pi2^v/M)$.
\begin{enumerate}[(a)]
\item For labels $x\ne x'$ with $\nu(x-x')=v$ one has $|s(x)-s(x')|\ge\Delta_v$, with equality when $x-x'=\pm2^v$.
Thus $\min\{|s(x)-s(x')|:\ x-x'\in\cO_{2^v,k}\}=\Delta_v,\qquad\Delta_0<\Delta_1<\cdots<\Delta_{k-1}=2. $
\item The orbit codeword of $x-x'$ in $\C_{(k)}$, with coordinates ordered $(k-1,k),(k-2,k),\dots,(0,k)$, is
$1^{k-v}0^v$. Therefore, the worst-case distance of a pair of signals is $\Delta_{k-w}$, where $w$ is the Hamming weight of
the orbit codeword of the label difference, and it decreases as the orbit of the difference moves up in the degeneration
order.
\item $x$ and $x'$ lie in the same subset at level $j$ of the set partitioning chain
$\Z/M\Z\supset2\Z/M\Z\supset\cdots\supset2^{k-1}\Z/M\Z$ (that is, in the same coset of $2^j\Z/M\Z$) if and only if the last
$j$ bits of the orbit codeword of $x-x'$ are $0$. In particular the minimum distance within the subsets at level $j$ is
$\Delta_j$.
\end{enumerate}
\end{proposition}

\begin{proof}
(a) We have $|s(x)-s(x')|=|s(x-x')-1|=|e^{2\pi it/M}-1|=2\sin(\pi t/M)$, where $t\in\{1,\dots,M-1\}$ represents $x-x'$.
Write $t=2^vu$ with $u$ odd. Both $t$ and $M-t$ are positive multiples of $2^v$ (because $v<k$), so
$2^v\le t\le M-2^v$. The function $t\mapsto\sin(\pi t/M)$ is concave on $[0,M]$ and symmetric about $M/2$, so on
$[2^v,M-2^v]$ it attains its minimum at the endpoints, where it equals $\sin(\pi2^v/M)$. Both endpoints lie in
$\cO_{2^v,k}$: $2^v=2^v\cdot1$ and $M-2^v=2^v(2^{k-v}-1)$ with $2^{k-v}-1$ odd. Finally $\pi2^v/M\le\pi/2$ for
$v\le k-1$, and $\sin$ is increasing on $[0,\pi/2]$, which gives the chain of inequalities; $\Delta_{k-1}=2\sin(\pi/2)=2$.

(b) By Example~\ref{ex:cyclic}, the ideal of an element of valuation $v$ is $\{(w,k):w\ge v\}$, which consists of the
first $k-v$ coordinates in the stated order. A step up in the degeneration order lowers $v$ and raises $w=k-v$, and
$\Delta_{k-w}$ decreases.

(c) $x-x'\in2^j\Z/M\Z$ if and only if $\nu(x-x')\ge j$, that is, if and only if the orbit codeword $1^{k-v}0^v$ has at
least $j$ trailing zeros. If $x\ne x'$ lie in the same coset of $2^j\Z/M\Z$, then $v\ge j$ and by (a) their distance is
at least $\Delta_v\ge\Delta_j$; the pair $x'=x+2^j$ attains $\Delta_j$.
\end{proof}

For an arbitrary group $\Apl$ the same mechanism is available through the fully invariant subgroups $A_J$ of
Theorem~\ref{thm:orbits}-(e). Since $a\in A_J$ if and only if $I(a)\subseteq J$, membership is a \emph{linear} test on
the orbit codeword:
\begin{equation}\label{eq:lintest}
a\in A_J \ \text{if and only if} \ \langle\boldsymbol{\chi}_{\Pl\setminus J},\boldsymbol{\chi}_{I(a)}\rangle=0.
\end{equation}
A chain of ideals $J_1\subseteq J_2\subseteq\cdots\subseteq J_m$ gives a chain of subgroups
$A_{J_1}\subseteq\cdots\subseteq A_{J_m}$ invariant under all endomorphisms, which can serve as a partition chain for
multilevel or coset coding of a signal set matched to $\Apl$ in the sense of Forney~\cite{b11}. By~\eqref{eq:lintest},
the level in such a chain at which two labels separate is read off from the orbit codeword of their difference by at most
$m$ inner products, and the exact ML decoders of this section can be used to estimate it from soft channel information.

\subsection{Error-correcting subcodes}

The orbit code itself has minimum distance $1$, since a cover $I\lessdot J$ in $J(\Pl)$ gives codewords at distance
$1$; it is a code for describing orbits rather than for correcting errors. Subcodes with larger distance are easily
found: if $\emptyset=I_0\lessdot I_1\lessdot\cdots\lessdot I_n=\Pl$ is a maximal chain of orbits (a linear extension),
then $\{\boldsymbol{\chi}_{I_{jd}}:0\le j\le\lfloor n/d\rfloor\}$ has minimum distance $d$, and its code polytope is a
simplex. Maximising the size of a family of ideals with pairwise symmetric differences at least $d$ is a natural
extremal problem in the distributive lattice $J(\Pl)$, which we leave open (Problem~\ref{prob:distance}). Note that for a
subcode the exactness of Theorem~\ref{thm:mlLP} is lost in general, since the convex hull of a subcode is a different
polytope.

\subsection{Rates of automorphism orbit codes}

The rate of a binary code $\C$ of length $n$ is $R(\C)=\frac1n\log_2|\C|$. The orbit code $\C_\lambda$ has length
$n_\lambda$, $N(\lambda)$ codewords and minimum distance $1$. The following result determines the order of magnitude of
its rate.

\begin{theorem}\label{thm:rate}
Let $\lambda$ be a partition with $t=|\Dl|$ distinct parts and $n=n_\lambda$, and let
$g(x)=\frac{\log_2(1+x)}{x}$ for $x>0$. Then the following statements hold.
\begin{enumerate}[(a)]
\item $n+1\le N(\lambda)\le\prod_{d\in\Dl}(d+1)\le(1+n/t)^t$.
\item $\dfrac{\log_2(n+1)}{n}\le R(\C_\lambda)\le g\bigl(\sqrt{n/2}\bigr)$. In particular
$R(\C_\lambda)=O\bigl(\log n/\sqrt n\bigr)$ and $R(\C_\lambda)\to0$ as $n_\lambda\to\infty$.
\item Every subcode of $\C_\lambda$, whatever its minimum distance, and every variable length expansion $E_m(\C_\lambda)$
of Remark~\ref{rem:varlength} has rate at most $R(\C_\lambda)$.
\end{enumerate}
\end{theorem}

\begin{proof}
(a) A linear extension of $\Pl$ gives a chain of $n+1$ distinct ideals, so $N(\lambda)\ge n+1$. By
Theorem~\ref{thm:orbits}, the codewords correspond to antichains of $\Pl$. By Proposition~\ref{prop:planar}, $\Pl$ is the
disjoint union of the $t$ chains $\Delta_d$, $d\in\Dl$, with $|\Delta_d|=d$, and an antichain meets each chain in at
most one element; so an antichain is determined by choosing, for each $d$, either no element or one of the $d$ elements
of $\Delta_d$. This gives at most $\prod_d(d+1)$ antichains. By the arithmetic--geometric mean inequality,
$\prod_d(d+1)\le\bigl(\frac1t\sum_d(d+1)\bigr)^t=(1+n/t)^t$.

(b) The lower bound is (a). For the upper bound, (a) gives $R(\C_\lambda)\le\frac tn\log_2(1+\frac nt)=g(n/t)$. The
function $g$ is decreasing on $(0,\infty)$: the derivative of $\ln(1+x)/x$ is $\bigl(\frac x{1+x}-\ln(1+x)\bigr)/x^2<0$,
since $\ln(1+x)>\frac x{1+x}$ for $x>0$. The $t$ distinct positive parts sum to $n$, so
$n\ge1+2+\cdots+t=\frac{t(t+1)}2>\frac{t^2}2$; thus $t<\sqrt{2n}$ and $n/t>\sqrt{n/2}$, so $g(n/t)<g(\sqrt{n/2})$.
Finally $g(x)=O(\log x/x)$ as $x\to\infty$.

(c) A subcode has at most $N(\lambda)$ codewords and the same length; an expansion has $N(\lambda)$ codewords and length
$\sum_xm(x)\ge n_\lambda$.
\end{proof}

\begin{table}[ht]
\centering
\begin{tabular}{rrlccc}
\toprule
$n$ & $\max N$ & a set $\Dl$ attaining it & $R(\C_\lambda)$ & chain & bound (b)\\
\midrule
4 & 6 & $\{3,1\}$ & 0.646 & 0.580 & 0.899\\
7 & 12 & $\{6,1\}$ & 0.512 & 0.429 & 0.813\\
10 & 24 & $\{7,2,1\}$ & 0.458 & 0.346 & 0.758\\
15 & 60 & $\{8,4,2,1\}$ & 0.394 & 0.267 & 0.695\\
20 & 128 & $\{12,5,2,1\}$ & 0.350 & 0.220 & 0.651\\
31 & 540 & $\{16,8,4,2,1\}$ & 0.293 & 0.161 & 0.585\\
40 & 1440 & $\{20,9,5,3,2,1\}$ & 0.262 & 0.134 & 0.548\\
63 & 12672 & $\{24,14,9,6,4,3,2,1\}$ & 0.216 & 0.095 & 0.486\\
\bottomrule
\end{tabular}
\caption{The largest number of orbits $N(\lambda)$ among all $\lambda$ with $n_\lambda=n$ and the corresponding rate, the
rate $\log_2(n+1)/n$ of the thermometer code (the case of a chain, which is the smallest possible rate by
Theorem~\ref{thm:rate}-(b)), and the upper bound of Theorem~\ref{thm:rate}(-b). The maximum was found by enumerating all
sets $D$ of distinct parts with sum $n$. For $n=7$, $10$ and $40$ the maximum is attained by more than one set (for
instance $\{5,2\}$ and $\{4,2,1\}$ also give $12$ orbits for $n=7$, and $\{6,3,1\}$ also gives $24$ for $n=10$); one of
them is listed.}\label{tab:rates}
\end{table}

Table~\ref{tab:rates} shows how the rate depends on the shape of $\lambda$. For a fixed length $n_\lambda$, the rate is
smallest when $\Pl$ is a chain (cyclic groups, or $\Dl\subseteq\{\lambda_1,\lambda_1-1\}$) and grows with the number of well-separated distinct parts, in accordance with Theorem~\ref{thm:width}: parts differing by at least $2$ produce
incomparable cyclic orbits and therefore many antichains. Interestingly, the optimal sets of parts at lengths $15$ and $31$
are $\{8,4,2,1\}$ and $\{16,8,4,2,1\}$. By Theorem~\ref{thm:rate}-(b) the rate always lies between $\log_2(n+1)/n$ and
$g(\sqrt{n/2})$, and tends to $0$ as the length grows; by Theorem~\ref{thm:rate}-(c) the same holds for all subcodes and
for the variable length expansions $E_m(\C_\lambda)$ of Remark~\ref{rem:varlength}, for instance with
$m(v,l)=|\cO_{p^v,l}|$ as in~\cite{b18}.

\subsection{Why automorphism orbit codes are significant}

The orbit code spends $n_\lambda$ bits on an orbit, rather than the $\lceil\log_2N(\lambda)\rceil$ bits of an arbitrary
labelling, and this redundancy is exactly what gives the code its structure. We summarise the features established in
this paper.

\begin{enumerate}[(1)]
\item \emph{Algebraic meaning of every bit.} The bit of a codeword at a position $(v,l)\in\Pl$ records whether some
component of an element of the orbit lies in a cyclic orbit that orbit covers the cyclic orbit $\cO_{p^v,l}$, the
support of a codeword is the order ideal of its orbit, inclusion of supports is degeneration of orbits
(Theorem~\ref{thm:orbits}), and membership in each fully invariant subgroup $A_J$ is a linear test~\eqref{eq:lintest}.

\item \emph{Lattice structure.} The codewords are closed under union and intersection of supports and form the
distributive lattice $J(\Pl)$; codewords of related groups are related by coordinate projections
(Section~\ref{sec:young}).

\item \emph{A complete and compact polyhedral description.} The code polytope is the order polytope $\cO(\Pl)$, with at
most $3n_\lambda$ explicitly known facets, explicitly known edges, diameter at most two, and computable volume and
Ehrhart polynomial (Theorem~\ref{thm:main8}).

\item \emph{Exact and efficient decoding.} Maximum-likelihood decoding over every memoryless binary-input channel is a
linear program with a totally unimodular constraint matrix, with no pseudocodewords, and it is solved by a single
minimum cut (Theorems~\ref{thm:mlLP} and~\ref{thm:mincut}), whereas for general binary linear codes maximum-likelihood
decoding is NP-hard~\cite{b4}.

\item \emph{Closed-form decoding on asymmetric and erasure channels.} On the Z-channel the optimal decoder is a
down-closure, with success probability governed by the antichains of $\Pl$, and on the erasure channel unique
decodability is governed by the boundary of the transmitted ideal (Theorems~\ref{thm:zchannel} and~\ref{thm:erasure}).

\item \emph{Links with signal design.} Cyclic orbit codes are the thermometer codes of analogue-to-digital conversion,
and for phase shift keying the orbit codeword of a label difference determines the worst-case Euclidean distance and the
level in Ungerboeck's set partitioning (Propositions~\ref{prop:thermo} and~\ref{prop:psk}).
\end{enumerate}

In short, automorphism orbit codes are a natural family of non-linear codes in which the algebra of finite abelian
groups, the combinatorics of partitions and posets, and the convex geometry of $0/1$-polytopes meet, and in which
decoding problems that are hard in general become exactly and efficiently solvable.

\subsection{Counting flags of orbits}

By Theorem~\ref{thm:main8}-(e) and (f), geometric invariants of the orbit code polytope count chains of orbits under
degeneration. For example, for $\Dl=\{m+2,m\}$ the number of maximal flags of orbits is $2^m$
(Corollary~\ref{cor:twoparts}), and for $\lambda=(3,1)$ the number of length-$k$ sequences of successive degenerations
of orbits is $\frac1{12}(k+1)(k+2)^2(k+3)$ (Example~\ref{ex:31poly}). Conversely, Ehrhart reciprocity
(Remark~\ref{rem:reciprocity}) shows that these counting functions vanish at $k=-1,\dots,-c$, where $c$ is the length of
a longest chain of nonzero orbits.

\section{Partitions, Young's lattice and projections}\label{sec:young}

In~\cite{b18} the codes attached to all partitions of $n$ are organised into a lattice isomorphic to Young's lattice. In
this section we describe the corresponding structure on the polytope side. All posets $\Pl$ live inside a single
infinite poset, the poset of all nonzero cyclic orbits under orbit cover, and enlarging the set of distinct parts of
$\lambda$ corresponds to a coordinate projection of order polytopes. We also count how many different orbit polytopes
arise from the partitions of a given integer.

\begin{proposition}\label{prop:projection}
Let $\Pi=\{(s,h)\in\Z^2:s\le0,\ h\ge1\}$ with the product order; it is the poset of all nonzero cyclic orbits of all
$\Z/p^\eta\Z$ under the orbit cover relation, that is, the poset $\mathcal{S}$ of bit strings of~\cite{b18,b19} without the
zero orbits. For finite $D\subseteq D'\subseteq\Z_{>0}$, the subposet $\Pi_D$ is an induced subposet of $\Pi_{D'}$, and
the coordinate projection $\R^{\Pi_{D'}}\to\R^{\Pi_D}$ maps $\cO(\Pi_{D'})$ onto $\cO(\Pi_D)$ and the orbit code of $D'$
onto the orbit code of $D$. In particular, if $D(\mu)\subseteq\Dl$, then $\conv(\C_\mu)$ is a coordinate projection of
$\conv(\C_\lambda)$, $N(\mu)\le N(\lambda)$, and $\omega(D(\mu))\le\omega(\Dl)$.
\end{proposition}

\begin{proof}
By Proposition~\ref{prop:planar}, $\Pi_D$ and $\Pi_{D'}$ are both induced subposets of $\Pi$, and
$\Pi_D\subseteq\Pi_{D'}$. If $I$ is an ideal of $\Pi_{D'}$, then $I\cap\Pi_D$ is an ideal of $\Pi_D$. Conversely, if $K$
is an ideal of $\Pi_D$, then $I={\downarrow}_{\Pi_{D'}}K$ is an ideal of $\Pi_{D'}$ with
$I\cap\Pi_D=\{y\in\Pi_D:y\le k\text{ for some }k\in K\}=K$, as the order on $\Pi_D$ is induced. Thus, the projection maps
the vertex set $\C(\Pi_{D'})$ onto $\C(\Pi_D)$, and therefore (being linear) the convex hull onto the convex hull. The
inequalities follow since projection is surjective on codewords and antichains of $\Pi_D$ are antichains of
$\Pi_{D'}$.
\end{proof}
 
\begin{example}\label{ex:n6}
The polytope of $\C_\lambda$ depends only on $\Dl$ (Theorem~\ref{thm:main8}-(a)). For $n=6$ the eleven partitions give
the ten sets $\Dl$
$\{6\},\{5,1\},\{4,2\},\{4,1\},\{3\},\{3,2,1\},\{3,1\},\{2\},\{2,1\},\{1\}$
(the partitions $(2,2,1,1)$ and $(2,1,1,1,1)$ share $D=\{2,1\}$), and since $\Pi_{\{3\}}\cong\Pi_{\{2,1\}}$ (both
chains with three elements) these yield nine pairwise non-isomorphic orbit polytopes, of dimensions
$6,6,6,5,3,6,4,2,3,1$ and with $7,10,9,8,4,8,6,3,4,2$ vertices respectively.
\end{example}

\section{Concluding remarks and open problems}\label{sec:open}

We have shown that automorphism orbit codes of finite abelian $p$-groups are, geometrically, order polytopes of explicit
planar posets, and that this gives them unusually good properties as codes: a compact, totally unimodular description of
the code polytope, exact LP decoding, and decoding by a single minimum cut, with closed-form decoders on the Z-channel
and the erasure channel. We also determined the order of magnitude of their rates, which tend to zero like
$O(\log n/\sqrt n)$, and explained how the resulting redundancy yields exact and efficient decodability and carries the
structural information of the orbits. On the way we corrected that ``edges of a code polytope are the
covers of the support order'' (true in one direction only), gave a new proof of the formula for the dimension of the
polytope of a binary linear code~\cite{b15}, and showed that the $p$-adic digit representation is linear only for the
automorphisms $u\equiv1\pmod{p^{k-1}}$. We close with some problems.

\begin{problem}\label{prob:edges}
Find a closed formula for the number of edges of $\cO(\Pl)$ in terms of $\Dl$. By Theorem~\ref{thm:main8}-(c) this is
the number of pairs of nested ideals with connected difference; the values $6,13,15,22,32,26,28,52,111$ in
Table~\ref{tab:invariants} suggest a formula of the type of Theorem~\ref{thm:count}. More generally, determine the
$f$-vector.
\end{problem}

\begin{problem}\label{prob:iso}
Classify the pairs $D\ne D'$ with $\Pi_D\cong\Pi_{D'}$. Examples are $\{k,k-1\}$ and $\{2k-1\}$, and $\{4,2,1\}$ and
$\{5,2\}$. For such pairs the orbit codes of non-isomorphic groups are equivalent and the numbers of orbits coincide.
\end{problem}

\begin{problem}\label{prob:distance}
For a given $d$, determine the maximum size of a family of order ideals of $\Pl$ with pairwise symmetric differences of
size at least $d$, that is, the largest subcode of $\C_\lambda$ with minimum distance $d$, and find such subcodes whose code
polytope still has a compact description.
\end{problem}

\begin{problem}\label{prob:tuples}
Orbits of $\Aut(A)$ on pairs and tuples of elements, and on subgroups, have been studied by Calvert, Dutta and
Prasad~\cite{b7} and by Anilkumar and Prasad~\cite{b2}. Define the corresponding orbit codes and describe their code
polytopes. Is there still a poset whose order polytope is the code polytope?
\end{problem}

\begin{problem}\label{prob:hom}
For finite groups $G,H$, the group $\Aut(H)$ acts on the homomorphism code $\Hom(G,H)$~\cite{b8}. For $G=\Z/p^k\Z$ and
$H=\Apl$, $\Hom(G,H)\cong H[p^k]$. Describe the $\Aut(H)$-orbits on $\Hom(G,H)$ and the convex geometry of the resulting
orbit codes, and relate them to the orbit covers of~\cite{b18}.
\end{problem}

\begin{problem}\label{prob:map}
If group elements rather than orbits are equally likely, the MAP decoder for the orbit minimises
$\langle\gamma,\boldsymbol{\chi}_I\rangle-\log|\cO_I|$. The orbit sizes are polynomials in $p$~\cite{b9}, \cite[Theorem
4.2]{b19}; for which $\lambda$ and $p$ is $I\mapsto\log|\cO_I|$ (approximately) modular, so that MAP decoding remains a
minimum cut problem?
\end{problem}

\section*{Acknowledgement}
This work was completed while the second author was visiting the Laboratory of Analysis, Geometry and Applications (LAGA, CNRS UMR 7539), University of Paris~8, Paris, France. He is grateful for the warm hospitality he received there and for many stimulating discussions.

\section*{Declaration of competing interest}
The authors declare that they have no known competing financial interests or personal relationships that could have appeared to influence the work reported in this paper.

\section*{Data availability}
Data sharing is not applicable to this article, as no datasets were generated or analysed during the current study.

\end{document}